\documentclass[11pt,reqno]{amsart}
\usepackage[margin=1in]{geometry}
\usepackage{amsmath,amssymb,amsthm,amscd,mathtools,palatino}
\usepackage[english]{babel}
\usepackage[dvipsnames]{xcolor}
\usepackage{enumitem,setspace,microtype,url,needspace}
\usepackage[hidelinks]{hyperref}
\usepackage{cleveref}
\theoremstyle{plain}
\newtheorem{theorem}{Theorem}
\newtheorem{proposition}{Proposition}[section]

\newtheorem{lemma}[proposition]{Lemma}

\theoremstyle{definition}
\newtheorem{definition}[proposition]{Definition}
\newtheorem{example}[proposition]{Example}

\theoremstyle{remark}
\newtheorem{remark}[proposition]{Remark}

\DeclareMathOperator{\Ad}{Ad}
\DeclareMathOperator{\ad}{ad}

\newcommand\restr[2]{{
  \left.\kern-\nulldelimiterspace
  #1
  \vphantom{\big|}
  \right|_{#2}
  }}

\DeclarePairedDelimiterX{\innerp}[2]{\langle}{\rangle}{#1,#2}

\newcommand{\R}{\mathbb{R}}

\DeclareMathOperator{\depth}{depth}

\DeclareMathOperator{\sslash}{/\mkern-4mu/}

\newcommand{\bm}{\prescript{b^m}{}{}}

\newcommand{\fg}{\mathfrak{g}}
\newcommand{\ft}{\mathfrak{t}}
\newcommand{\inv}{^{-1}}

\newcommand{\map}{\longrightarrow}

\begin{document}
\title{Stratified singular symplectic reduction}
\author{Juan Brieva}
\address{Juan Brieva, SYMCREA, UPC-Barcelona }
\email{juanbrieva@gmail.com}

\author{Andrew Dancer}
\address{ Andrew Dancer, Mathematical Institute, Andrew Wiles Building, Oxford OX2 6GG, United Kingdom and Jesus College, Oxford OX1 3DW, United Kingdom.
}
\email{andrew.dancer@maths.ox.ac.uk}

\author{Eva Miranda}\address{Eva Miranda, Laboratory of Geometry and Dynamical Systems \&
SYMCREA, Department of Mathematics \& IMTech, Universitat Polit\`{e}cnica de Catalunya and
\\ CRM Centre de Recerca Matem\`{a}tica, Campus de Bellaterra
Edifici C, 08193 Bellaterra, Barcelona
 }\thanks{Eva Miranda is supported by the Catalan Institution for Research and Advanced Studies via an
 ICREA Academia Prize 2021 and by the Spanish State
Research Agency, through the research project PID2023-146936NB-I00 by the Spanish State Research Agency MCIU/AEI / 10.13039/501100011033/ FEDER, UE and the Severo Ochoa and Mar\'{\i}a de Maeztu Program for Centers and Units
of Excellence in R\&D (project CEX2020-001084-M). She is also supported by the AGAUR grant with code 2025SGR00878 for GEOMVAP (Geometry of Manifolds and Applications).}
 \email{ eva.miranda@upc.edu}

\begin{abstract}
We extend the theory of $b^m$-symplectic reduction to the situation where the group action is not free.
For a $b^m$-Hamiltonian action of a compact connected Lie group on a
compact connected $b^m$-symplectic manifold without boundary and with
nonempty critical hypersurface $Z$, either the highest modular weight
is nonzero on each connected component of $Z$ or all modular weights
vanish on every component of $Z$. In the first case, reduction on a compact critical component with a compact leaf gives the stratified symplectic quotient of that leaf by its full stabiliser. In the second, each component of the ordinary zero quotient meeting the critical set is stratified $b^m$-symplectic if the action is free on
the intersection of the critical set with the zero level. The reduction statements themselves require no compactness of the ambient manifold.

\end{abstract}

\maketitle

\section{Introduction}

Consider a particle moving in the plane under a central force. Rotational symmetry ensures that its angular momentum is conserved, and once that momentum has been fixed, the radius $r$ and the radial momentum $p_r$ determine the state of the particle up to rotation. The reduced phase space is thus the half-plane $\{r>0\}$, endowed with the symplectic form $dr\wedge dp_r$.

\smallskip
This is, of course, the simplest instance of symplectic reduction. Given a Hamiltonian action of a compact Lie group $G$, the moment map $\mu$ gathers together the momenta associated with the symmetry; one fixes their value and passes to the quotient by the group. At the zero level, to which we shall confine ourselves throughout, the result is the orbit space $\mu^{-1}(0)/G$. The theorem of Marsden--Weinstein and Meyer furnishes this quotient with a symplectic form whenever the action is free on $\mu^{-1}(0)$~\cite{marsden1974reduction,Meyer}. Where the stabilisers vary, the quotient may be singular; Sjamaar and Lerman showed, however, that its pieces of fixed orbit type nevertheless carry symplectic forms~\cite{sjamaar1991stratified,BatesLerman}.

\smallskip
In the present article the singularity is present \emph{before} reduction, in the symplectic form itself. A \emph{$b^m$-symplectic form} $\omega$ on a manifold $M$ is symplectic away from a smooth hypersurface $Z$, the \emph{critical hypersurface}, along which it has a pole of order $m$. Consequently, the inverse of $\omega$ extends across $Z$ to a smooth Poisson bivector whose rank drops by two on $Z$, so that the symplectic leaves lying in $Z$ are of codimension one in the hypersurface. The radial problem above illustrates how such a pole can arise~\cite{Invitation}: the substitution $r=2/x^2$ carries $r=\infty$ to $x=0$ and transforms $dr\wedge dp_r$ into
\[
  -\frac{4}{x^{3}}\,dx\wedge dp_r ,
\]
a $b^3$-symplectic form whose critical hypersurface is $\{x=0\}$; the pole thus encodes the behaviour of the system at infinity. It is natural, then, to ask whether the pole survives reduction and, should it do so, how it is situated with respect to the orbit-type strata of the quotient. This is the question to which the present paper is addressed.

\smallskip
A product of two surfaces already shows two fundamentally different types of possible behaviour. Let $B=(-1,1)\times S^1$ be a cylinder with coordinates $(f,\theta)$, let $\sigma$ denote the standard area form on $S^2$, and equip $B\times S^2$ with the $b^m$-symplectic form
\[
  \omega=\frac{df}{f^m}\wedge d\theta+\sigma .
\]
Its critical hypersurface $Z=\{f=0\}$ is $S^1\times S^2$, and the symplectic leaves within $Z$ are the spheres $\{\theta\}\times S^2$. Suppose first that the circle rotates the sphere about its vertical axis. For a suitable choice of orientation the moment map is the height function, the zero level is the product of $B$ with the equator, and the quotient is the cylinder $B$ with its $b^m$-symplectic form $\frac{df}{f^m}\wedge d\theta$, so the pole survives. Suppose instead that the circle acts by translation in $\theta$. This action carries each spherical leaf to another, and its Hamiltonian diverges at $f=0$. As explained in~\cite{matveeva2023Reduction}, the appropriate reduction now takes place on $Z$ itself, and the reduced space $Z/S^1$ is the sphere with its ordinary area form $\sigma$: now the pole has disappeared.

\smallskip
What distinguishes the two actions is whether or not they are tangent to the symplectic leaves in $Z$, and it is this distinction that the \emph{modular weights} are designed to capture for a general group action. On each connected component of $Z$, the modular weights are covectors on the Lie algebra $\mathfrak g$ of $G$, recording the coefficients of the singular terms in the Hamiltonians of the infinitesimal generators. The highest weight vanishes on an element $\xi\in\mathfrak g$ precisely when the generator of $\xi$ is tangent to the symplectic leaves of that component. In the product example, the rotation has all its weights equal to zero, whereas the translation has nonzero highest weight. For free actions, Matveeva and the third author devised a reduction procedure adapted to each of these two regimes~\cite{matveeva2023Reduction}; our purpose here is to extend both to actions with nontrivial stabilisers.

\smallskip
Under suitable hypotheses these two regimes are in fact the only possible ones. Proposition~\ref{prop:weight-dichotomy} shows that on a critical component which is compact, or which contains a compact leaf, the vanishing of the highest weight forces the vanishing of all lower weights. Proposition~\ref{prop:global-weights} promotes this to a global statement on a compact connected manifold without boundary: either the highest weight is nonzero on every critical component, or all weights vanish on every component. For $m=1$, Guillemin, Miranda, Pires and Scott established the analogous dichotomy for effective Hamiltonian torus actions on connected manifolds having a compact leaf in each critical component~\cite[Theorem~16]{GMPSConvexity}. Our argument, which rests on Morse--Bott theory, applies in the compact setting to every $m\geq1$ and to every compact connected Lie group, and requires no assumption on the leaves. Remarks~\ref{rem:noncompact-weights} and~\ref{rem:mixed-open} indicate that, in the absence of compactness, intermediate behaviour may arise.

\smallskip
The first of our main results, Theorem~\ref{thm:transverse}, concerns the case of nonzero highest weight. We consider a compact connected critical component containing a compact symplectic leaf $\mathcal L$, and define the level $\mathbf 0$ within that component by means of those components of the moment map which extend smoothly across it. The resulting quotient $M\sslash_{\mathbf 0}G$ is then the Sjamaar--Lerman reduced space of $\mathcal L$ under the action of its full stabiliser $G_{\mathcal L}$. In particular, the pole disappears, while the orbit-type stratification of the quotient is retained. In the product example above $G_{\mathcal L}$ is trivial and one recovers the leaf $S^2$ itself. In general, however, $G_{\mathcal L}$ may be disconnected even when $G$ is connected, and the football space of Example~\ref{ex:spindle} illustrates the effect of its components on the quotient.

\smallskip
The second result, Theorem~\ref{redweight0}, concerns actions all of whose modular weights vanish. Here the ordinary zero level $\mu^{-1}(0)$ may meet $Z$. Provided the action is free on $Z\cap\mu^{-1}(0)$, each connected component of the quotient that meets the image of $Z$ possesses a connected, dense free stratum, on which the reduced form is $b^m$-symplectic with the image of $Z$ as its critical hypersurface. The lower strata all lie away from this hypersurface and carry ordinary symplectic forms. The reduced structure is obtained by gluing free $b^m$-reduction near the hypersurface to Sjamaar--Lerman reduction away from it, and it is this construction that motivates our notion of a \emph{stratified $b^m$-symplectic space}.

\smallskip
Finally, Section~\ref{sec:examples} illustrates both constructions by means of cotangent bundle, mechanical and moduli-space examples. In particular we consider
a model from mechanics, the softened three-body problem, where a $b^3$-pole lies at infinity whilst an orbit-type singularity appears in the finite region. An example using Goldman twists on moduli spaces of flat connexions shows how different choices of the acting group can alter both the location of the pole and the strata that arise.

\section{Preliminaries}
In this section we gather some background material on symplectic reduction, $b^m$-symplectic structures and stratified spaces.

\subsection{Marsden--Weinstein reduction in Symplectic Geometry}

The classical reduction theorem is due to Marsden--Weinstein and, independently, Meyer~\cite{marsden1974reduction,Meyer}. It gives a symplectic structure on a regular quotient by a free proper Hamiltonian action.

\begin{definition}
    An action of a group $G$ on a symplectic manifold $(M,\omega)$ is called \textbf{Hamiltonian} if $G$ acts by symplectomorphisms and there exists a $G$-equivariant moment map $M\map \fg^*$ such that
    \begin{equation} \label{moment}
        \iota_{\xi^M}\omega = d\langle \mu, \xi \rangle\quad \forall \xi\in\fg,
    \end{equation}
    where $\langle\cdot,\cdot\rangle $ is the natural pairing of $\fg^*$ and $\fg$, and $\xi^M$ is the fundamental vector field generated by $\xi$ in $M$. The triple $(M,\omega,\mu)$ is called a \textbf{Hamiltonian $G$-space}.
\end{definition}

For a Hamiltonian action, equation~\eqref{moment} gives
\[
\ker d\mu_p=(T_p(G\cdot p))^{\omega}.
\]
Thus local freeness on $\mu^{-1}(0)$ implies regularity of that level. The null directions of the restricted form are precisely the orbit directions. This gives the reduced form on $\mu^{-1}(0)/G$ directly (for the orbifold formulation see~\cite{guillemin2002moment}).

\begin{theorem}[Symplectic Reduction]\label{thm:MWReduction}
    Let $(M,\omega,\mu)$ be a $G$-Hamiltonian space with moment map $\mu$ and assume $G$ acts (locally) freely and properly on the zero level set $\mu^{-1}(0)$. Then
    \begin{equation}
        M\sslash G :=\mu\inv(0)/G
    \end{equation}
    is a symplectic manifold (orbifold), with the unique symplectic form $\omega_0$ satisfying $\pi^*\omega_0=i^*\omega$, where $i:\mu^{-1}(0)\hookrightarrow M$ and $\pi:\mu^{-1}(0)\to M\sslash G$ are the inclusion and quotient maps.
\end{theorem}

Reduction at a value $\xi\in\fg^*$ can be expressed using the \emph{shifting trick}:
\[
M_\xi=\mu^{-1}(\mathcal O_\xi)/G\cong\mu^{-1}(\xi)/G_\xi.
\]
where $G_\xi$ is the coadjoint stabiliser and ${\mathcal O}_\xi$ is the coadjoint orbit through $\xi$ with the Kirillov-Kostant-Souriau symplectic structure. Equivalently, we reduce $M\times\mathcal O_{-\xi}$ at zero, with moment map $(p,\zeta)\mapsto\mu(p)+\zeta$ and the coadjoint-orbit form chosen consistently with~\eqref{moment}. This identification also holds at singular values; regularity is an additional hypothesis, not a consequence of shifting.

\subsection{Stratifications and reduction at singular values}

\subsubsection{Stratified spaces}\label{sec:strat}
When the action we consider for the reduction is not free, the reduction construction no longer yields a symplectic manifold. However, Sjamaar and Lerman~\cite{sjamaar1991stratified} proved that for proper actions, the reduced space is partitioned into a set of symplectic manifolds that fit nicely together, a \textit{symplectic stratified space}.

The notion of stratified spaces we consider is in the sense of Mather~\cite{Mather2012notes}, which follows the concepts introduced by Thom~\cite{Thom1969ensembles}, as recalled in~\cite{Pflaum2001}. This notion is distinct from the one used in~\cite{sjamaar1991stratified}, but its chart language allows us to apply tools from differential geometry.

\begin{definition}
A \textbf{decomposed space} is a locally compact, Hausdorff, paracompact, second-countable topological space $X$ equipped with a locally finite partition $\mathcal P=\{S_i\}$ of locally closed manifolds $S_i\subseteq X$ called pieces, which satisfy the \textit{frontier condition}: for every pair of pieces \(S,R\in \mathcal{P}\) such that \(R\cap \bar{S}\neq \emptyset\), then \(R\subseteq \bar{S}\).

This condition gives a partial ordering on the pieces of \(\mathcal P\).
We will write \(R\leq S\) when \(R\subseteq \bar{S}\) and call \(R\) a boundary piece of \(S\).

We say a decomposition \(\mathcal{Z}_{1}\) is \textit{coarser} than \(\mathcal{Z}_{2}\) if every piece of \(\mathcal{Z}_{2}\) lies inside a piece of \(\mathcal{Z}_{1}\).
\end{definition}

\begin{definition}
The \textit{depth} of a point \(x \in X\) is defined as 

\[
    \depth(x):=\sup\{ k\in \mathbb{N}\,| \,\exists S_{0},\dots,S_{k}\in \mathcal{Z}:x \in S_{0} \text{ and }S_{0}<\dotsi < S_{k}\}.
\]

\end{definition}

For all points \(x\) and \(y\) in the same piece \(S\), this supremum is trivially realised by the same sequence of pieces, and therefore the depth of a piece is well defined as the depth of one of its points \(\depth(S):=\depth(x)\). The depth of the space is given by the supremum of depths \[\depth(X):=\sup\{ \depth(S)|S\in \mathcal{Z} \}.\]

Two subsets \(A,\ B\) of a topological space are called equivalent at a point \(x \in X\) if there exists an open neighbourhood \(U\) of \(x\) such that \(A\cap U=B\cap U\). The equivalence class under this relation of a set \(A\) is called the \textit{set-germ} of \(A\) at \(x\) and is denoted as \([A]_{x}\).

\begin{definition}
    A \textit{stratification} on a locally compact, paracompact second countable Hausdorff space \(X\) is a mapping that assigns a set-germ \(\mathcal{S}_{x}\) of a locally closed subset to every point \(x \in X\), such that for every point \(x \in X\) there exists a neighbourhood \(U\) and a decomposition \(\mathcal{Z}_{ U}\) of \(U\)  such that for all \(y\in S\in \mathcal{Z}_{ U}\) we have that \(\mathcal{S}_{y}=[S]_{y}\).

    A space \(X\) with a stratification \(\mathcal{S}\) is called a stratified space. Every decomposition \(\mathcal{Z}\) of \(X\) induces a stratification by associating to \(x\) the set-germ of the piece it lies inside of. Two decompositions are said to be equivalent if they induce the same stratification.
\end{definition}

\begin{proposition}
    For every stratified space \((X,\mathcal{S})\) there exists a unique decomposition \(\mathcal{Z_{S}}\), called the \textit{canonical decomposition}, which satisfies the following minimal property: for every open set \(U\subset X\) and decomposition \(\mathcal{Z}\) inducing \(\mathcal{S}\) over \(U\), the restriction \(\mathcal{Z}_{\mathcal{S}}|_{U}\) is coarser than \(\mathcal{Z}\).
\end{proposition}

The decomposition \(\mathcal{Z_{S}}\) will often be denoted by abuse of notation as \(S\). The pieces of \(S\) are called the \textbf{strata} of \(X\). The depth and dimension of a point \(x\in X\) is defined with respect to the decomposition \(S\). However, as they are local, they depend only on the set-germ of the decomposition, and any other equivalent decomposition \(\mathcal{Z}\) inducing \(\mathcal{S}\) preserves both quantities. This can be used to construct the canonical decomposition from any equivalent one (cf.\ \cite[App.~A]{pflaum2019equivariantcontroldataneighborhood}).

\begin{proposition}\label{prop:canonical_decomposition}
    Let \((X,\mathcal{S})\) be a stratified space. For each \(d,m \in \mathbb{N}\) consider the set
    \[
        S_{d,m}=\{ x \in X\mid\depth(x)=d,\;\dim(\mathcal{S}_{x})=m\}.
    \]
    This set is a smooth manifold and the partition \((S_{d,m})_{d,m \in \mathbb{N}}\) is the canonical decomposition of the stratification \(\mathcal{S}\), and the strata are the manifolds \(S_{d,m}\).
\end{proposition}

We denote by \(X^\circ\) the union of the strata of depth \(0\), which is an open and dense subset of \(X\). If \(X^\circ\) is of constant dimension, it is a single stratum, which we then call the \textit{top stratum}.

When describing reduced spaces, we use the orbit-type decomposition, refined into connected components if needed for the frontier condition. Its pieces induce the Mather stratification above; the coarsest canonical decomposition may combine disconnected pieces with the same dimension and depth. We distinguish these conventions when listing orbit-type pieces in the examples.

\begin{definition}[{\cite[App.~A]{pflaum2019equivariantcontroldataneighborhood}}]\label{def:stratifiedMap}
    A continuous map \(f:X\to Y\) between stratified spaces \((X,\mathcal{S})\) and \((Y,\mathcal{R})\) is called a \textit{stratified map} if \(f(\mathcal{S}_{x})\subset \mathcal{R}_{f(x)}\) for all \(x \in X\) and if the restriction of \(f\) to each connected component \(S\) of a stratum of \((X,\mathcal{S})\) is a smooth map into the stratum \(R_{S}\) of \((Y,\mathcal{R})\) containing \(f(S)\). If moreover all restrictions \(f|_{S}:S\to R_{S}\) are immersions (resp.\ submersions), \(f\) is called a \textit{stratified immersion} (resp.\ a \textit{stratified submersion}).
\end{definition}

\subsubsection{Singular Smooth Structures}

Several notions of smooth structure on a stratified space appear in the literature. We follow the one introduced by Pflaum~\cite{Pflaum2001}, based on singular charts, for two reasons. First, it allows us to work in local coordinates and with local normal forms, which are among the most basic techniques of differential geometry, in a more direct way than the alternatives. Second, although it differs from the notion used by Sjamaar and Lerman \cite{sjamaar1991stratified}, which prescribes instead a subalgebra of continuous functions restricting to smooth functions on each stratum, every smooth (symplectic) stratified space in Pflaum's sense is one in the sense of Sjamaar--Lerman (cf.\ \cite{Pflaum2001}), and the singular reduction of a Hamiltonian \(G\)-space does carry a smooth symplectic structure in Pflaum's sense (cf.\ \cite{Pflaum2001}). It is therefore coherent to work throughout with his construction.

\begin{definition}
    A \textit{singular chart} of class \(\mathcal{C}^{m}\)  is a continuous map \(\mathrm{x}:U\rightarrow \mathbb{R}^n\) of an open set \(U\subset X\) satisfying the following:
    \begin{enumerate}[label=\arabic*)]
        \item \(\mathrm{x}\) is a homeomorphism onto its image.
        \item The restriction \(\mathrm{x}_{|U\cap S}\) is a \(\mathcal{C}^m\)-diffeomorphism onto a \(\mathcal{C}^m\)-submanifold of \(\mathbb{R}^n\) for every stratum \(S\in \mathcal{S}\).
        \item The image \(\mathrm{x}(U)\) is locally closed in \(\mathbb{R}^n\).
    \end{enumerate}
    If condition 3) is not fulfilled, we call \(\mathrm{x}\) a \textit{weak} singular chart.
\end{definition}

Two (weak) singular charts \(\mathrm{x}:U\rightarrow \mathbb{R}^n\) and \(\mathrm{y}:V\rightarrow \mathbb{R}^{n'}\) are called \textit{compatible} if for every point \(p \in U\cap V\) there exists a neighbourhood \(W\subset U\cap V\), an integer \(N\geq \max(n,n')\), open sets \(O,O'\subset \mathbb{R}^{N}\) with \(\mathrm{x}(W)\subset O\) and \(\mathrm{y}(W)\subset O'\) (via the standard embeddings \(\mathbb{R}^{n},\mathbb{R}^{n'}\hookrightarrow\mathbb{R}^{N}\)), and a \(\mathcal{C}^{m}\)-diffeomorphism \(H:O\rightarrow O'\) such that \(\mathrm{y}_{|W}=H\circ \mathrm{x}_{|W}\).

A family \(\mathcal{U}=\{ \mathrm{x}_{j}:U_{j}\rightarrow \mathbb{R}^{n_{j}} \}\) over a covering \(X=\bigcup U_{j}\) of compatible (weak) singular charts is called a (weak) \textit{singular atlas} of class \(\mathcal{C}^{m}\). Two (weak) singular atlases \(\mathcal{U},\mathcal{V}\) are called \textit{compatible} if every chart \(\mathrm{x}_{i}\in \mathcal{U}\) is compatible with any chart \(\mathrm{y}_{j}\in \mathcal{V}\). The compatibility of (weak) singular atlases forms an equivalence relation.

\begin{definition}
     A maximal (weak) singular atlas of class \(\mathcal{C}^{m}\) on a stratified space \(X\) is called a (weak) \(\mathcal{C}^{m}\)-structure in general and a (weak) smooth structure in case \(m=\infty\).
\end{definition}

As in the case of smooth manifolds, the singular structure can be defined either using a maximal atlas or an equivalence class of atlases. It is enough to give a fixed atlas to define a singular smooth structure.

The smooth structure allows us to define a structure sheaf \(\mathcal{C}_{X}^{\infty}\), called the sheaf of \textit{smooth functions}.

\begin{definition}
    Let \(U\subset X\) be an open set. We define \(\mathcal{C}_{X}^{\infty}(U)\) as the set of all continuous functions \(g:U\to \mathbb{R}\) such that for all points \(x \in U\) and all singular charts \(\mathrm{x}: \tilde{U}\to \mathbb{R}^{n}\), with \(x \in \tilde{U}\), there exists an open set \(U_{x}\subset U\cap \tilde{U}\) containing \(x\) and a smooth function \(\tilde{g}:\mathbb{R}^{n}\to \mathbb{R}\) such that \(g_{|U_{x}}=\tilde{g}\circ \mathrm{x}_{|U_{x}}\).
\end{definition}

One can check that these sets satisfy the sheaf axioms, and moreover that it is a fine sheaf. We will usually denote it, when no confusion is possible, by \(\mathcal{C}^{\infty}\).

\begin{remark}
    For stratified spaces with \(\mathcal{C}^{m}\)-structures, one can define analogously, for every \(k\leq m\), the sheaf \(\mathcal{C}_{X}^{k}\) of \(k\)-times differentiable functions on \(X\) using the pullback of the corresponding sheaves on \(\mathbb{R}^{n}\). However, we will usually work on stratified spaces with smooth structures.
\end{remark}

One can now introduce the notion of smooth maps between stratified spaces with smooth structures.

\begin{definition}
    Let \((X,\mathcal{S}_{X},\mathcal{C}_{X}^{\infty})\), \((Y,\mathcal{S}_{Y},\mathcal{C}_{Y}^{\infty})\) be two stratified spaces with smooth structure. A \textit{smooth map} \(f:X\to Y\) is a continuous map such that for every open \(V\subset Y\) and every \(g\in \mathcal{C}_{Y}^{\infty}(V)\), we have \(g\circ f\in \mathcal{C}_{X}^{\infty}(f^{-1}(V))\).
\end{definition}

\begin{remark}
    Note that a smooth map between stratified spaces may not be a stratified map, and that a stratified map may not be smooth.
\end{remark}

\subsubsection{Whitney Conditions}
Whitney conditions are restrictions that can be imposed on stratified spaces to guarantee the good behaviour of certain constructions. They constrain the behaviour of limit tangent spaces along the boundaries of strata.

\begin{definition}
    Let \(R,S\subset \mathbb{R}^n\) be two submanifolds and \(x \in R\) a point. The pair \((R,S)\) is \((A)\)-regular at \(x\) if it satisfies condition \((A)\) of Whitney:

    \((A)\) -- For every sequence \((x_{k})_{k\in \mathbb{N}}\) of points \(x_{k}\in S\) such that \(\lim_{ k \to \infty }x_{k}=x\) and such that the sequence of tangent spaces \((T_{x_{k}}S)_{k\in \mathbb{N}}\) converges in the Grassmannian to a subspace \(\tau \subset \mathbb{R}^n\) one has \(T_{x}R\subset \tau\).

    The pair \((R,S)\) is said to be \((B)\)-regular at \(x\) if it satisfies condition \((B)\) of Whitney:

    \((B)\) -- Let \((x_{k})_{k\in \mathbb{N}}\) be a sequence of points \(x_{k}\in S\) and \((y_{k})_{k\in \mathbb{N}}\) a sequence of points in \(R\) such that \(\lim_{ k \to \infty }x_{k}=\lim_{ k \to \infty }y_{k}=x\), $x_k\ne y_k$
. If the sequence of tangent spaces \((T_{x_{k}}S)_{k\in \mathbb{N}}\) converges in the Grassmannian to a subspace \(\tau \subset \mathbb{R}^n\) and the sequence \((\overline{x_{k}y_{k}})_{k\in \mathbb{N}}\) of secants converges in the projective space to a line \(\ell\subset \mathbb{R}^n\), then one has that \(\ell\subset \tau\).

\end{definition}

One can prove that these conditions are invariant under \(\mathcal{C}^{1}\)-diffeomorphisms. Therefore, it is clear what it means for a pair of submanifolds \((R,S)\) of a \(\mathcal{C}^{1}\)-manifold \(M\) to be \((A)\)- or \((B)\)-regular at a point \(x \in R\). Moreover, we can define an \((A)\)-regular and \((B)\)-regular stratified space  as a stratified space \(X\) with smooth structure such that for every singular chart \(\mathrm{x}:U\rightarrow \mathbb{R}^n\) and every pair of strata \(R,S\subset X\) the submanifolds \(\mathrm{x}(R)\) and \(\mathrm{x}(S)\) are respectively \((A)\)- and \((B)\)-regular.

One can see that every \((B)\)-regular space is \((A)\)-regular. Moreover, all (complex or real) algebraic and analytic varieties possess a \((B)\)-regular stratification~\cite{Whitney1965tangents}.

\subsubsection{Stratified tangent bundle}
\begin{definition}
    Given a stratified space \( (X,\mathcal{S}) \),  its tangent space is defined as the set-theoretic union
    \[
    TX:=\bigcup_{S\in \mathcal{S}}TS
    \]
    with the canonical projection map
    \[
    \pi:=\pi_{TX}:TX\rightarrow X,\quad TS\ni v\mapsto \pi_{TS}(v)\in S
    \]
\end{definition}
If \(X\) carries a smooth structure \(\mathcal{C}^{\infty}_{X}\), we endow $TX$ with the following topology.

For an open \(U\subset X\) with a singular chart \(\mathrm{x}:U\rightarrow O\subset \mathbb{R}^n\), we define the set \(TU:=\pi ^{-1}(U)\) and the map \(T\mathrm{x}: TU\rightarrow TO\subset \mathbb{R}^{2n}\) by requiring that 
\((T\mathrm{x})_{|TS\cap TU}=T(\mathrm{x}_{|S\cap U})\) for all strata \(S\). We now give \(TX\) the coarsest topology such that all \(TU\subset TX\) are open and the \(T\mathrm{x}\) are continuous. This topology makes \(\pi\) a continuous function, which is differentiable on each space \(TS\). Using the properties of \(X\), it is easy to see that the \(TS\) are locally closed subspaces of \(TX\) and that the partition of \(TX\) into these manifolds is locally finite. One can now ask whether this tangent space is stratified and, more particularly, whether it inherits a smooth structure. The answer lies in one of the Whitney conditions seen above.

\begin{theorem}[{\cite[Thm.~2.1.2]{Pflaum2001}}]\label{thm:PflaumTangent}
    The stratified tangent bundle \(TX\) of a stratified space with smooth structure is a stratified space with \(\pi :TX\rightarrow X\) a topological projection if and only if \(X\) satisfies the Whitney condition \((A)\). The stratified tangent space \(TX\) inherits then a canonical weak smooth structure \(\mathcal{C}^{\infty}_{TX}\) determined by the singular charts \(T\mathrm{x}\), where \(\mathrm{x}\) is any singular chart of \(X\). The projection \(\pi\) is smooth and a morphism of stratified spaces.
\end{theorem}

\begin{remark}
Here a \emph{topological projection} means a continuous open surjection. Equivalently, for every subset $A\subset X$,
\[
\pi^{-1}(\overline A)=\overline{\pi^{-1}(A)}.
\]
This property is stronger than merely inducing the quotient topology; that weaker condition would not characterize Whitney $(A)$-regularity.
\end{remark}

\begin{definition}[{\cite[Def.~2.6.1]{Pflaum2001}}]\label{def:PoissonStratified}
    Let \(X\) be an \((A)\)-regular stratified space. A smooth section \(\Lambda :X\rightarrow TX\otimes TX\) of the fibrewise tensor square of the stratified tangent bundle is called a Poisson bivector if it is skew-symmetric and for every stratum \(S\) the restriction \(\Lambda _{|S} :S\rightarrow TS\otimes TS\) is a smooth Poisson bivector on \(S\).

    An \((A)\)-regular stratified space \(X\) with a Poisson bivector \(\Lambda\) is called a Poisson stratified space. In the case that all strata \(S\) obtain a symplectic structure from \(\Lambda _{|S}\), we call \(X\) a stratified symplectic space.
\end{definition}

\subsubsection{Sjamaar--Lerman Reduction}
Now, we recall the main result from Sjamaar--Lerman~\cite{sjamaar1991stratified}, the generalization of the Marsden--Weinstein reduction to nonfree actions.

\begin{theorem}[Sjamaar--Lerman Reduction]\label{thm:SingularReduction}
    Let $(M,\omega,\mu)$ be a Hamiltonian space for a compact Lie group $G$, with equivariant moment map $\mu$. Properness of $\mu$ is not required for the local stratification statement.
    If $H$ is a subgroup of $G$, let $M_{(H)}$ denote the set of points in $M$ whose stabiliser is $G$-conjugate to $H$.

    The reduced space $M_0=\mu^{-1}(0)/G$ is now a stratified symplectic space with decomposition
    \begin{equation}
        M_0=\bigsqcup_{(H)\leq(G)}(M_0)_{(H)},
    \end{equation}
    where $(M_0)_{(H)} = \left( M_{(H)}\cap \mu\inv(0)\right) /G$ is decomposed into its connected manifold pieces, each of which is a symplectic manifold with natural symplectic form $(\omega_0)_{(H)}$, which is determined by the fact that its pullback to  $M_{(H)}\cap \mu^{-1}(0)$ coincides with the restriction of the symplectic form on $M$.
\end{theorem}

An important thing to note is the fact that the definition of stratified symplectic space we are using is not the one used by Sjamaar and Lerman in~\cite{sjamaar1991stratified}, but one that is more restrictive. However, it was proven by Pflaum in~\cite{Pflaum2001} that Sjamaar--Lerman reduction yields a symplectic stratified space in the sense of Definition~\ref{def:PoissonStratified}.

For a possibly nonproper moment map, each connected component of the reduced space has a connected open dense principal stratum~\cite[Theorem~5.9 and Remark~5.10]{sjamaar1991stratified}. This componentwise statement is the one needed below, because restriction to $M\setminus Z$ need not preserve properness of a moment map. The extension to proper actions of possibly noncompact groups is discussed in~\cite{BatesLerman}.

\subsection{Singular symplectic manifolds}
We recall relevant definitions and properties of \(b^m\)-manifolds, a generalization of symplectic manifolds where the form is allowed to be singular on a hypersurface of the manifold.
\begin{definition}
    A $b$-\textbf{manifold} $(M,Z)$ is an oriented manifold $M$ together with an embedded, closed, oriented hypersurface $Z$. We refer to $Z$ as the {\em critical set} or the {\em critical hypersurface}.
\end{definition}

\begin{definition}
    A $b$-\textbf{map} is a map $f:(M_1,Z_1)\map (M_2,Z_2)$ between $b$-manifolds such that $f$ is transverse to $Z_2$ and $f\inv(Z_2)=Z_1$.
\end{definition}

\begin{definition}
    For $m>1$, a $b^m$-{\bf manifold} consists of the above data $(M,Z)$ together with a fixed $(m-1)$-jet $j_Z$ of a defining function along $Z$~\cite{Scott}. For $m=1$ this extra datum is vacuous. 

    \medskip
    If $f$ represents $j_Z$, then for $m \geq 1$ a $b^m$-{\bf vector field} is a smooth vector field $V$ satisfying $V(f)\in f^m C^\infty$ near $Z$. 
\end{definition}

All actions and coordinate changes in this category preserve the defining jet $j_Z$. 
Working with $j_Z$, rather than with a particular defining function, makes the construction independent of the choice of representative $f$. 
In parts of the literature, a defining function $f$ is fixed for convenience; this, in turn, fixes the jet $j_Z$. 
In practice, we will suppress $j_Z$ from the notation.
\smallskip
In coordinates $(f,x_2,\ldots,x_d)$, where $d=\dim M$, the $b^m$-vector fields form a locally free $C^{\infty}(M)$-module with frame
\[
 f^m\partial_f,\ \partial_{x_2},\ldots,\partial_{x_d},
\]
which depends only on the jet \(J_{Z}\) of \(f\). Intuitively, we may think of $b^m$-vector fields as being tangent to $Z$ to order $m$ at points of $Z$.

\begin{definition}
    The $b^m$-\textbf{tangent bundle} of $(M,Z)$ is the unique vector bundle that has as sections $b^m$-vector fields. It is denoted by $\bm TM$.
\end{definition}

The existence and uniqueness of the $b^m$-tangent bundle is derived from the Serre-Swan Theorem~\cite{swan1962vector}. From this object, we can define the $b^m$-cotangent bundle.

\begin{definition}
    The $b^m$-\textbf{cotangent bundle} of a $b$-manifold is defined as the dual of the tangent bundle, $\bm T^*M=(\bm TM)^*$.
\end{definition}

\begin{definition}
    A $b^m$-\textbf{form of degree} $k$ is a smooth section of $\bigwedge^k(\bm T^*M)$.
\end{definition}

We can use the dual basis of the local one we obtained for $b^m$-vector fields, obtaining then the basis $\{df/f^m,dx_2,\ldots,dx_d\}$.
The space of $b^m$-forms is $\bm\Omega^k(M)=\Gamma(\bigwedge^k\bm T^*M)$, and the exterior derivative defines a complex whose cohomology is $\bm H^*(M)$.
This is related to de Rham cohomology as follows:
\begin{theorem}[The $b^m$-Mazzeo-Melrose theorem~\cite{Scott,melrose1993atiyah}]
    \[\bm H^*(M)\cong H^*(M)\oplus (H^{*-1}(Z))^m.\]
\end{theorem}

Among the $b^m$-forms, we can focus on a special type of forms of degree 2 that mimic the standard symplectic form.

\begin{definition} \label{def:bmSymplectic}
    For a $b$-manifold $(M^{2n},Z)$, we say that a $b^m$-form of degree two $\omega\in\bm\Omega^2(M)$ is a $b^m$-\textbf{symplectic form} if $\omega$ is closed and $\omega_p$ is an element of maximal rank of $\bigwedge^2(\bm T_p^* M)$ for all points $p\in M$. We say that the triple $(M,Z,\omega)$ is a $b^m$-\textbf{symplectic manifold}.
\end{definition}

We can describe a $b^m$-symplectic form in a neighbourhood of the critical set $Z$, in a way that makes precise our intuition that a $b^m$ structure has an order $m$ pole along $Z$. To be precise, in a collar neighbourhood $U=Z\times(-\varepsilon,\varepsilon)$, the $b^m$-symplectic form can be written as

\begin{equation}\label{eq:bsymplecticLocal}
{\omega = \sum_{j = 1}^{m}\frac{df}{f^j} \wedge \pi^*(\alpha_{j}) +  \beta },
\end{equation}

where $\beta$ is a closed 2-form on $U$, the $\alpha_j$ are closed one-forms on $Z$, $\pi:U\map Z$ is the projection of $U$ onto the critical set $Z$, and $f$ is the defining function for $Z$. The nondegeneracy of the form \(\omega\)  implies that \(\alpha_{m}\) is nowhere vanishing and that \(\beta|_Z\) is of maximal rank. The form $\alpha_m$ defines the symplectic foliation of the Poisson structure associated with $\omega$ on \(Z\), and  $\beta$ gives the symplectic form on the leaves of the foliation.

The Laurent expansion (\ref{eq:bsymplecticLocal}) determines a cosymplectic pair $(\alpha_m,\beta_Z)$ on $Z$, where $\beta_Z=\beta|_Z$ and $\alpha_m\wedge\beta_Z^{n-1}$ is nowhere zero. Its Reeb vector field $R$ is uniquely characterized by
\[
 \alpha_m(R)=1,\qquad \iota_R\beta_Z=0.
\]
This characterization and its use in describing the critical set of a $b^m$-symplectic manifold are discussed by Brugu\'{e}s--Miranda--Oms~\cite[Section~2.2, Definition~2.27 and the discussion following Definition~2.28]{BruguesMirandaOms2024}.

\begin{proposition}
    If $Z$ is compact and connected and has a compact symplectic leaf $\mathcal L$, it is a mapping torus of a symplectomorphism of $\mathcal L$ ~\cite{guillemin2011codimension,BruguesMirandaOms2024}. With the normalization of $\alpha_m$ fixed, the Reeb flow gives a return time $c>0$ and a presentation
    \[
     Z\cong\bigl([0,c]\times\mathcal L\bigr)\big/\bigl((c,x)\sim(0,\varphi(x))\bigr),
    \]
    where $\varphi$ is the first-return map.
    Indeed, Cartan's formula gives $\mathcal L_R\alpha_m=0$ and $\mathcal L_R\beta_Z=0$. Thus the Reeb flow preserves the foliation and its leafwise symplectic forms, and its return map is a symplectomorphism. The number $c$ is the return time to the leaf, not necessarily a period of each Reeb orbit; the return map $\varphi$ need not be the identity.
\end{proposition}

For $m=1$ this is the familiar modular-period description. For $m>1$ one must use the cosymplectic Reeb field rather than assert that a Poisson modular vector field is transverse to the leaves. For the local bivector $f^m\partial_f\wedge\partial_\theta$, its modular vector field relative to the coordinate volume is, up to sign, $m f^{m-1}\partial_\theta$, which vanishes on $Z$ when $m>1$.

\smallskip
Similarly to the case of symplectic manifolds, there is an analogue of the Darboux theorem which says that 
for fixed $m$, the local normal form at a point of $Z$ depends only on the dimension.

\begin{theorem}[$b^m$-Darboux]
    Let $(M^{2n},Z,\omega)$ be a $b^m$-symplectic manifold, and $p\in Z$ a point in the critical set. Then, there exist a coordinate chart centred at $p$ such that the hypersurface $Z$ is locally defined by $y_1=0$, and
    \begin{equation}\label{eq:bmDarbouxFrom}
            \omega = dx_1 \wedge \frac{dy_1}{y_1^m} + \sum_{i = 2}^n dx_i \wedge dy_i.
    \end{equation}
\end{theorem}

\subsubsection{Group actions and modular weights}
An action on a $b^m$-manifold preserves $Z$ and its defining jet. For compact $G$ we choose a $G$-invariant representative $f$ and an invariant collar, so that the Laurent coefficients in~\eqref{eq:bsymplecticLocal} are invariant.

\begin{definition}\label{def:bm-action}
    A $G$-action is $b^m$-Hamiltonian if it preserves $\omega$ and has an equivariant moment map with components satisfying
    \[
        \iota_{\xi^M}\omega=d\mu^\xi,\qquad \xi\in\fg.
    \]
    Near a connected component of $Z$, the allowed components have the form
    \[
        \mu^\xi=-a_1(\xi)\log|f|+
        \sum_{j=2}^m\frac{a_j(\xi)}{j-1}f^{1-j}+h^\xi,
        \qquad h^\xi\in C^\infty(M),
    \]
    with a single smooth regular part $h^\xi$ across the hypersurface. The sum is empty for $m=1$.
\end{definition}

The sign of the logarithmic term follows from
$\iota_{\xi^M}(df/f^j\wedge\alpha_j)=-\alpha_j(\xi^M)df/f^j$.
This convention is used in all examples below.

\medskip
As mentioned in the introduction, the concept of {\em modular weights}
is important in describing how the group action interacts with the
critical set $Z$. Note from equation (\ref{eq:bsymplecticLocal}) and the subsequent discussion that $G$ will preserve the foliation on $Z$ in the sense that it sends leaves to (possibly different) leaves.

\begin{definition}\label{def:weights}
For each connected component $Z_i\subset Z$, the modular weights of the $G$-action are the covectors defined by:
\[
 a_{j,Z_i}(\xi)=\alpha_j(\xi^{Z_i}),\qquad \xi\in\fg,\quad 1\le j\le m .
\]
Indeed, $d(\alpha_j(\xi^{Z_i}))=0$ by closedness and invariance. We write $a_j$ when a single component is under consideration.
\end{definition}

\begin{proposition}[Modular weights on one critical component]\label{prop:weight-dichotomy}
    Let $Z_0$ be a connected component of the critical hypersurface of a $b^m$-Hamiltonian action, with invariant Laurent expansion and globally defined smooth regular parts $h^\xi$ as above. If $Z_0$ is compact without boundary, or if its symplectic foliation has a compact leaf without boundary, then
    \[
     \ker a_m\subseteq\bigcap_{j=1}^m\ker a_j.
    \]
    Consequently, exactly one of the following alternatives holds:
    \[
     a_m\ne0,\qquad\text{or}\qquad a_1=\cdots=a_m=0.
    \]
    If $a_m\ne0$, every lower weight is proportional to it: $a_j=c_j a_m$ for constants $c_j\in\R$.
\end{proposition}

\begin{proof}
Fix $\xi\in\ker a_m$. The vector field $\xi^{Z_0}$ is tangent to the symplectic foliation $\ker\alpha_m$. The Hamiltonian equation, evaluated on vectors tangent to a leaf $\mathcal L$, gives
\[
 \iota_{\xi^{\mathcal L}}\omega_{\mathcal L}
       =d(h^\xi|_{\mathcal L}).
\]
If $\mathcal L$ is compact, take a maximum $p$ of $h^\xi|_{\mathcal L}$. If instead $Z_0$ is compact, take a maximum of $h^\xi|_{Z_0}$ and let $\mathcal L$ be the leaf through it. In either case the leafwise differential vanishes at $p$. Nondegeneracy of $\omega_{\mathcal L}$ gives $\xi^{Z_0}(p)=0$. Since each $\alpha_j(\xi^{Z_0})=a_j(\xi)$ is constant on $Z_0$, it follows that $a_j(\xi)=0$ for every $j$. This proves the kernel inclusion. If $a_m=0$, its kernel is all of $\fg$, so all weights vanish. Otherwise, a linear functional vanishing on $\ker a_m$ is a scalar multiple of $a_m$.
\end{proof}

One can also ask what happens if $Z$ has more than one component.
For $m=1$, Guillemin--Miranda--Pires--Scott proved an analogous result for effective Hamiltonian tori of any rank on connected $M$, with a compact leaf in each component of $Z$~\cite[Theorem~16]{GMPSConvexity}. The toric case has nonzero weight on every component~\cite[Claim~13]{ToricActionsBsymplectic}. For $b^m$-actions, Matveeva--Miranda explicitly use nonvanishing on one component as sufficient in the setting of~\cite[Section~2.4, following Definition~2.9]{matveeva2023Reduction}, referring to the torus convexity theory of~\cite{MR3868423}. 

\smallskip
The following proof in the compact ambient case also covers nonabelian groups and does not require compact leaves.

\begin{proposition}[Modular weights on distinct critical components]\label{prop:global-weights}
    Let a compact connected Lie group $G$ act in a $b^m$-Hamiltonian way on a compact connected manifold $M$ without boundary, with $Z\ne\varnothing$ and moment components as in Definition~\ref{def:bm-action}. Then either $a_{m,Z_i}\ne0$ for every component $Z_i$ of $Z$, or $a_{j,Z_i}=0$ for every $i$ and every $j$. 
\end{proposition}

\begin{proof}
Suppose that a zero and a nonzero highest weight occur. Let $D$ be the union of the components with nonzero highest weight. Fix a maximal torus $T\subset G$. Each weight is $\operatorname{Ad}(G)$-invariant, so each nonzero weight is nonzero on $\ft=\operatorname{Lie}(T)$, since every element of $\fg$ is conjugate into $\ft$. The compact hypersurface $Z$ has finitely many components. We can therefore choose an integral $\xi\in\ft$ outside the finitely many kernels $ \ker(a_{m,Z_i}|_{\ft})$ for $Z_i\subset D$. Let $X$ generate its circle action and set $H=\mu^\xi$.

Let $U$ be the component of $M\setminus D$ containing a component $Z_0$ with zero highest weight. Proposition~\ref{prop:weight-dichotomy} shows $H$ is smooth on $U$. Its Laurent term of highest order gives $|H|\to\infty$ on approach to $D$, logarithmically for $m=1$. Hence $H:U\to\R$ is proper by compactness of $M$. Moreover, the boundary $\partial_M U$ is nonempty and contained in $D$, so $H$ is unbounded on $U$.

We claim that $H$ is Morse--Bott on $U$, with even indices and coindices. Off $Z$ this is the usual circle moment-map calculation~\cite{AtiyahConvexity}. At a point of $Z\cap U$, all the weights vanish and the invariant collar description (\ref{eq:bsymplecticLocal}) gives $dH=\iota_X\beta$. Since $X$ is tangent to the symplectic leaf $L$, a point is critical precisely when it is fixed. At such a point $p$, the isotropy representation on $T_pM$ of the circle subgroup generated by $X$  splits as $T_pL$ and two trivial real lines. Indeed, the successive normal lines to $L\subset Z\subset M$ are circle representations and an invariant metric splits the filtration as a direct sum. These two directions lie in the tangent to the fixed set and hence in the Hessian kernel. On $T_pL$ the ordinary Hamiltonian circle calculation gives kernel $(T_pL)^{S^1}$ and even index and coindex. Thus the full Hessian has kernel exactly tangent to the fixed set, and its index and coindex agree with those on $L$.

The maximum and minimum of $H|_{Z_0}$ give extrema on the respective leaves through these points. By the Hessian calculation they are in fact local extrema on $U$. We
shall now use our index calculation to show these extrema are in fact global. 

Let $C$ be a connected critical manifold of local minima with $H |_{C} = c$. Properness implies $C$ is compact, and hence Morse-Bott normal form implies that for a regular value $a>c$ sufficiently close to $c$ the sublevel set $H \leq a$ has a connected component $K$ containing $C$, contained in a  tubular neighbourhood of $C$, and satisfying $H \geq c$ on $K$. Suppose now there were a point $q$ with $H(q)< c$, so $q$ would have to belong to a different component of $H \leq a$. As $U$ is connected, we may draw a path from $C$ to $q$, and choosing a regular value $b$ greater than the maximum of $H$ on this path we see that the two components must merge between levels $a$ and $b$. Properness ensures the slab $H^{-1}([a,b])$ is compact so the Morse-Bott handle attachment argument applies. An index zero critical set just creates a new component, while a handle of index at least two has a connected attaching sphere bundle over each connected critical manifold so cannot merge components. As we have shown, all indices are even; the required merger is impossible.

So $H \geq c$ throughout $U$, and in particular an end along which $H \rightarrow - \infty$ is impossible as it would give rise to points with $H < c$ that are ruled out by the above argument. We have shown that the local minimum at $C$ is global, and applying the same argument to $-H$, whose indices are the coindices of $H$ and are therefore still even, shows the same conclusion for maxima. Hence $H$ is bounded on $U$, a contradiction to our earlier observation.
The last assertion about the lower weights follows component by component from Proposition~\ref{prop:weight-dichotomy}.
\end{proof}

\begin{remark}[Intermediate weights outside the compact setting]\label{rem:noncompact-weights}
    The compactness assumption cannot simply be dropped. For $m>1$ and $1\le k<m$, consider
    \[
     M=(-\varepsilon,\varepsilon)_f\times\R_y\times S^1_\theta\times\R_p,
     \qquad Z=\{f=0\},
    \]
    with
    \[
     \omega=\frac{df}{f^m}\wedge dy+
             \frac{df}{f^k}\wedge d\theta+d\theta\wedge dp.
    \]
    This form is closed and $b^m$-nondegenerate, since
    $\omega^2=2(df/f^m)\wedge dy\wedge d\theta\wedge dp$.
    The circle action translating $\theta$ has
    \[
     \iota_{\partial_\theta}\omega=-\frac{df}{f^k}+dp=d\mu,
     \qquad
     \mu=\begin{cases}
           -\log|f|+p,&k=1,\\
           f^{1-k}/(k-1)+p,&k>1.
          \end{cases}
    \]
    Its highest modular weight is zero, whereas $a_k(\partial_\theta)=1$. Here $\alpha_m=dy$, and the symplectic leaves of $Z$ are the noncompact cylinders $\{y=\mathrm{constant}\}\cong S^1\times\R$. Thus the compactness assumptions of Proposition~\ref{prop:weight-dichotomy} do not hold, and indeed the conclusion of this Proposition fails.
\end{remark}

\begin{remark}[Coexistence without compactness]\label{rem:mixed-open}
    Both alternatives can occur on distinct components for a fixed circle action on a connected open manifold. On
    \[
     M=\bigl((-1,1)^2_{u,v}\setminus\{(0,0)\}\bigr)\times S^1_\theta\times S^1_\phi,\qquad
     \omega=\frac{du}{u^m}\wedge d\theta+\frac{dv}{v^m}\wedge d\phi ,
    \]
    the axes $u=0$ and $v=0$, with their intersection removed, form a smooth embedded hypersurface $Z$. Use $u$ or $v$ as the local defining jet on its respective branches. Rotation of $\theta$ has Hamiltonian $-\log|u|$ for $m=1$ and $u^{1-m}/(m-1)$ for $m>1$. Its highest weight is $1$ on the branch $u=0$ and all its weights vanish on the branch $v=0$. Each leaf in these branches is an open cylinder. This is the smooth-divisor analogue of the product construction in~\cite[Section~6.1]{GMPSConvexity}.
\end{remark}

For background on modular weights see~\cite{ToricActionsBsymplectic,MR3868423,matveeva2023Reduction}. Away from $Z$, the moment map takes values in $\fg^*$ in the ordinary sense. If some weight is nonzero, the corresponding component has no finite value on $Z$.

\begin{remark}\label{thm:decompositionbAction}
    For a compact connected group acting transversely to the compact-leaf foliation, the leaf stabiliser is a closed codimension-one subgroup, and a finite cover of $G$ splits as a circle times a connected group. Finite-cover descriptions and equivariant normal forms are developed in~\cite{BKM,matveeva2023Reduction}. The full leaf stabiliser need not be connected. In the reduction theorem below we use the full leaf stabiliser, not just its identity component.
\end{remark}

\begin{remark}[The slice used in singular reduction]\label{thm:bmslice}
    Once a Hamiltonian action on a leaf $\mathcal L$ has been obtained, the relevant symplectic slice at a zero-level point $z$ is
    \[
     V_z=(T_z(H\cdot z))^{\omega_{\mathcal L}}/T_z(H\cdot z),
     \qquad H=G_{\mathcal L}^0.
    \]
    The orbit is isotropic because the leafwise moment map vanishes. With stabiliser $H_z$, the Marle--Guillemin--Sternberg model is a neighbourhood of the zero section in
    \[
     H\times_{H_z}\bigl((\mathfrak h/\mathfrak h_z)^*\times V_z\bigr).
    \]
    In particular, $T_zM/T_z(G\cdot z)$ is a smooth normal space, not in general a symplectic slice. We use the ordinary leafwise model~\cite{guillemin1984normal,Marle}.
\end{remark}

As remarked above, when $a_m\ne0$, a finite ordinary moment level set lies outside the corresponding component of $Z$. Reduction on $Z$ is instead defined by the smooth components indexed by $\ker a_m$, as in Definition~\ref{def:levelZ}. We denote this level by $\mathbf0$; it is not an element of $\fg^*$ and does not designate a common signed infinity for all approaches to $Z$.

\begin{theorem}[Free reduction on the critical hypersurface]\label{thm:bmMWnonZero}~\cite{matveeva2023Reduction}
    Under the compactness, connectedness and compact-leaf hypotheses of Theorem~\ref{thm:transverse}, assume $a_m\ne0$ and that $G$ acts freely, respectively locally freely, on the level $\mu^{-1}(\mathbf0)$ of Definition~\ref{def:levelZ}. Then its quotient is a symplectic manifold, respectively a symplectic orbifold. Equivalently, it is the leafwise reduction by the full leaf stabiliser $G_{\mathcal L}$.
\end{theorem}

This is the free-case conclusion of~\cite{matveeva2023Reduction}, stated in the notation used here. Since the level lies inside $Z$, it may not be described as an ordinary transverse $b^m$-submanifold by pulling back the pole term.

\medskip
When instead all modular weights vanish, $\mu$ is smooth and the ordinary zero level may meet both $Z$ and $M\setminus Z$. The logarithmic or higher-order singular direction now remains in the quotient.
\begin{theorem}[Free reduction with vanishing modular weights]
    \label{thm:bmMWZero}\cite{matveeva2023Reduction,Marrero}
    Let a compact Lie group act in a $b^m$-Hamiltonian way with all modular weights zero. If its action on $\mu^{-1}(0)$ is free, respectively locally free, the quotient is a $b^m$-symplectic manifold, respectively orbifold, with critical set $(Z\cap\mu^{-1}(0))/G$. If this set is empty, the quotient is ordinary symplectic.
\end{theorem}
At a point of $Z\cap\mu^{-1}(0)$ the fundamental vector fields are tangent to its symplectic leaf. Local freeness and the leafwise moment-map equation imply that $d\mu$ restricted to the leaf is surjective. Thus the zero level is regular and transverse to $Z$, as required for the pullback and descent of the $b^m$-form.

\medskip
In the next section we shall prove an analogue of Theorem~\ref{thm:bmMWZero} where we retain the  local regularity near $Z$ while allowing nonfree orbits elsewhere. We shall also prove a separate theorem dealing with the transverse reduction whose entire level lies in $Z$, generalising Theorem~\ref{thm:bmMWnonZero} to the nonfree case.

\section{Stratified reduction of singular symplectic manifolds}

\subsection{The case of nonvanishing highest modular weight}
We will state the \(b^m\)-symplectic reduction theorem of a general \(b^m\)-Hamiltonian action. As in the free case, the reduction erases the symplectic singularity. However, due to the lack of freeness, we will obtain stratification singularities in the quotient. As in~\cite{matveeva2023Reduction}, the direction transverse to the symplectic foliation of \(Z\) is quotiented first, and what remains is a Hamiltonian action on a symplectic leaf, to which we will apply Sjamaar--Lerman reduction (Theorem~\ref{thm:SingularReduction}).

During this section, we will denote by \(G\) a compact connected Lie group acting on a \(b^m\)-manifold \((M^{2n},Z,\omega)\) that acts in a \(b^m\)-Hamiltonian way, with \(G\)-equivariant moment map \(\mu\). We assume that the critical set \(Z\) is compact and connected, and that its symplectic foliation has a compact leaf, and that the highest modular weight \(a_{m}\) does not vanish.
For disconnected $Z$, connectedness of $G$ makes each $Z_i$ invariant. This construction applies separately to each compact $Z_i$ with a compact leaf and $a_{m,Z_i}\ne0$, using its own kernel and leaf stabiliser. On compact connected $M$, Proposition~\ref{prop:global-weights} shows that the nonvanishing test has the same outcome on all components.

\medskip
As in the free situation, the interesting case is to reduce at $\mathbf{0}$ so the level set is contained in the critical set $Z$.
We put $\mathfrak h=\ker a_m$, so Proposition~\ref{prop:weight-dichotomy} gives $a_j|_{\mathfrak h}=0$ for every $j$. Thus all components $\mu^\eta$, $\eta\in\mathfrak h$, extend smoothly across $Z$. Conversely, smooth extension forces $a_m(\eta)=0$. These functions $\mu^{\eta}$ are defined up to an additive constant but we fix a choice of such constants throughout the following discussion.

\begin{definition}\label{def:levelZ}
    Under the hypotheses of this subsection, let $\mu_{\mathfrak h}:Z\to\mathfrak h^*$ be given by the smooth extensions
    $\langle\mu_{\mathfrak h}(z),\eta\rangle=\mu^\eta(z)$. Define
    \[
     \mu^{-1}(\mathbf0):=\{z\in Z:\mu_{\mathfrak h}(z)=0\},
     \qquad M\sslash_{\mathbf0}G:=\mu^{-1}(\mathbf0)/G.
    \]
    The bold symbol distinguishes this construction from ordinary zero-level reduction.
\end{definition}

We shall identify this quotient with a reduction on one leaf. We first establish 
some results about the relation between $Z$, a leaf in $Z$, and the respective moment maps.

\begin{lemma}\label{lem:leafStructure}
    Let \(\mathcal{L}\) be a compact leaf of \(Z\) and \(G_{\mathcal{L}}:=\{ g\in G:g\mathcal{L}=\mathcal{L} \}\).
    \begin{enumerate}[label=(\roman*)]
        \item \(G_{\mathcal{L}}\) is a closed normal subgroup of $G$ such that \(G_{\mathcal{L}}/G_{\mathcal{L}}^0\) is a finite cyclic group. Its Lie algebra is \(\mathfrak{h}\), an ideal of codimension one in \(\mathfrak{g}\).

        \item \(G\cdot \mathcal{L}=Z\) and \(\Psi:G\times_{G_{\mathcal{L}}}\mathcal{L}\to Z,\;[g,x]\mapsto g\cdot x\), is a \(G\)-equivariant diffeomorphism. In particular, if \(x,y\in \mathcal{L}\) and \(y=g\cdot x\), then \(g\in G_\mathcal{L}\) and \(G_{x}=(G_{\mathcal{L}})_{x}\)

        \item For \(x,y\in \mathcal{L}\), the stabilisers \(G_{x}\) and \(G_{y}\) are conjugate in \(G\) if and only if they are conjugate in \(G_{\mathcal{L}}\).

        \item The map \(\mu_{\mathcal{L}}:\mathcal{L}\to \mathfrak{h}^*,\;\langle \mu_{\mathcal{L}},\eta\rangle:=\mu^{\eta}|_{\mathcal{L}}\) is a proper equivariant moment map for the action of \(G_{\mathcal{L}}\) on \((\mathcal{L},\omega_{\mathcal{L}})\). The set \(\mu ^{-1}(\mathbf{0})\) is compact and \(G\)-invariant, \(\mu ^{-1}(\mathbf{0})\cap \mathcal{L}=\mu ^{-1}_{\mathcal{L}}(0)\), and \(\mu ^{-1}(\mathbf{0})=G\cdot \mu ^{-1}_{\mathcal{L}}(0)\)
    \end{enumerate}

\end{lemma}

\begin{proof}
(i) Since \(\alpha_{m}\) is closed and for \(\xi,\zeta \in \mathfrak{g}\), \(\alpha_{m}(\xi^{Z})\) and \(\alpha_{m}(\zeta^Z)\) are constant,
\[
    \alpha_{m}([\xi^Z,\zeta^Z])=\xi^{Z}(\alpha_{m}(\zeta^Z))-\zeta^Z(\alpha_{m}(\xi^Z))-d\alpha_{m}(\xi^Z,\zeta^Z)=0,
\]
and as \([\xi,\zeta]^Z=\pm[\xi^Z,\zeta^Z]\), the map  $a_m$ is a nonzero Lie algebra homomorphism \(\mathfrak{g}\to \mathbb{R}\). Its kernel \(\mathfrak{h}\) is therefore an ideal of codimension one.

If \(g_{k}\to g\) with \(g_{k}\in G_{\mathcal{L}}\) and \(x \in \mathcal{L}\), then \(g\cdot x=\lim g_{k}\cdot x \in \mathcal{L}\), as \(\mathcal{L}\) is closed, so \(g\mathcal{L}=\mathcal{L}\), and \(G_{\mathcal{L}}\) is therefore closed. (We note that as $\mathcal L$ is a compact connected manifold then $g \mathcal L \subseteq \mathcal L$ implies $g \mathcal L = \mathcal L$).

If \(\eta \in \mathfrak{h}\), the flow \(\eta^Z\) is tangent to the foliation, it preserves every leaf and \(\exp(\mathbb{R}\eta)\subset G_{\mathcal{L}}\). Conversely, if \(\exp(\mathbb{R}\eta)\subset G_{\mathcal{L}}\), then \(\eta^Z\) is tangent to \(\mathcal{L}\) and \(a_{m}(\eta)=0\). Hence the Lie algebra of \(G_{\mathcal{L}}\) is \(\mathfrak{h}\). As \(\mathfrak{h}\) is an ideal, \(\Ad_{\exp \xi}\mathfrak{h}=e^{\ad \xi }\mathfrak{h}=\mathfrak{h}\) for $\xi \in \mathfrak{g}$. Hence \(\exp(\mathfrak{g})\), which generates \(G\), normalises \(G_{\mathcal{L}}^{0}\). This means that \(G/G_{\mathcal{L}}^{0}\) is a compact connected one-dimensional Lie group, \(S^{1}\), and the subgroup \(G_{\mathcal{L}} /G_{\mathcal{L}}^{0}\) is  a closed zero-dimensional subgroup of $S^1$, and therefore finite cyclic. \(G_{\mathcal{L}}\) is normal as \(G /G_{\mathcal{L}}^{0}\) is abelian. For any other leaf \(g\mathcal{L}\), its stabiliser is \(g G_{\mathcal{L}}g^{-1}=G_{\mathcal{L}}\).

(ii) Choose \(\zeta\) such that \(a_{m}(\zeta)\neq 0\) so $\zeta \notin \mathfrak h = {\rm Lie}(G_{\mathcal L})$. For any leaf \(\mathcal{L}\) the map \(A:G\times \mathcal{L}\to Z,\;A(g,x)=g\cdot x\), is a submersion, as the differential at \((g,x)\) contains \(dg_{x}(T_{x}\mathcal{L})\) and \(\frac{d}{ds}\big|_{s=0}A(g\exp(s\zeta),x)=dg_{x}(\zeta^{Z}(x))\), and \(T_{x}\mathcal{L}+\mathbb{R}\zeta^Z(x)=T_{x}Z,\) since \(\zeta^Z(x)\notin T_{x}\mathcal{L}\) and \(T_{x}\mathcal{L}\) has codimension one. Therefore \(G\cdot \mathcal{L}\) is open. It is also closed, as it is the image of the compact set \(G\times \mathcal{L}\). As \(Z\) is connected and \(G\cdot \mathcal{L}\subset Z\), we see \(Z=G\cdot \mathcal{L}\).

If \(g\cdot x=y\), with \(x,y\in \mathcal{L}\), then \(y\in g\mathcal{L}\cap \mathcal{L}\), so from above \(g\in G_{\mathcal{L}}\), and in particular \(G_{x}\subset G_{\mathcal{L}}\). The group \(G_{\mathcal{L}}\) acts freely on \(G\times \mathcal{L}\) by \(h\cdot(g,x)=(gh^{-1},h\cdot x)\), so \(G\times_{G_{\mathcal{L}}}\mathcal{L}\) is a manifold of dimension \(1+(2n-2)=\dim Z\) and the quotient map is a submersion. The \(G_{\mathcal{L}}\)-invariant submersion \(A\) for \(\mathcal{L}\) descends to the surjective submersion \(\Psi\). It is injective, as if \(g\cdot x=g'\cdot x'\), then for \(h=g'^{-1}g\in G_{\mathcal{L}}\) one has \([g,x]=[g'h,x]=[g',h\cdot x]=[g',x']\). As \(\Psi\) is a bijective submersion between manifolds of the same dimension, it is a diffeomorphism.

(iii) We fix an \(\Ad\)-invariant inner product on \(\mathfrak{g}\), with \(\zeta\) spanning \(\mathfrak{h}^{\perp}\). For \(\eta \in \mathfrak{h}\) and \(\xi \in \mathfrak{g}\), \(\langle [\xi,\zeta],\eta\rangle=-\langle \zeta,[\xi,\eta]\rangle=0\), so \([\xi,\zeta]=\lambda\zeta\) with \(\lambda|\zeta|^{2}=\langle [\xi,\zeta],\zeta\rangle=0\). Hence \(\zeta\) is central, and since \(G\) is connected, \(\exp(\mathbb{R}\zeta)\) is central in \(G\). The subgroup \(G_{\mathcal{L}}^0\exp(\mathbb{R}\zeta)\) contains a neighbourhood of the identity, as \(\mathfrak{h}\oplus \mathbb{R}\zeta=\mathfrak{g}\), so it is open and equal to \(G\). If \(G_{x}=gG_{y}g^{-1}\), setting \(g=hc\) with \(h\in G_{\mathcal{L}}^0\) and \(c\) central, we obtain \(G_{x}=hG_{y}h^{-1}\). The reverse implication is trivial.

(iv) On \(M\setminus Z\), \(\eta^M\) is the Hamiltonian vector field of \(\mu^{\eta}\). As both are smooth near \(Z\), this holds by density in the singular locus. 
Restricting to $\mathcal L$, to which $\eta^M$ is tangent for $\eta\in\mathfrak h$, gives \(\iota_{\eta^{\mathcal{L}}}\omega_{\mathcal{L}}=d(\mu^{\eta}|_{\mathcal{L}})\). The equivariance \(\mu^{\eta}(g\cdot x)=\mu^{\Ad_{g^{-1}}\eta}(x)\) holds on \(M\setminus Z\), and extends to \(Z\) by continuity, as \(\Ad_{g}\mathfrak{h}=\mathfrak{h}\). This gives the equivariance of \(\mu_{\mathcal{L}}\) and the \(G\)-invariance of \(\mu ^{-1}(\mathbf{0})\). Properness and compactness follow from the compactness of \(\mathcal{L}\) and \(Z\). The identity \(\mu ^{-1}(\mathbf{0})\cap \mathcal{L}=\mu ^{-1}_{\mathcal{L}}(0)\) is the definition of \(\mu_{\mathcal{L}}\), and by (ii) every \(z\in \mu ^{-1}(\mathbf{0})\) has a translate in \(\mathcal{L}\cap \mu ^{-1}(\mathbf{0})\).

\end{proof}
We can now prove our theorem about $b^m$-reduction for nonvanishing highest modular weight.

\begin{theorem}[The \(b^m\)-Sjamaar--Lerman reduction]\label{thm:transverse}
    Let \(G\) be a compact connected Lie group acting on a \(b^m\)-symplectic manifold \((M^{2n},Z,\omega)\) in a \(b^m\)-Hamiltonian way, and with a \(G\)-equivariant moment map \(\mu\). Suppose that \(Z\) is compact and connected with a compact symplectic leaf \(\mathcal{L}\). 
    Assume $a_m\ne0$, so some orbit direction is transverse to the symplectic foliation within $Z$.

    Under these hypotheses, the reduced space \(M\sslash G=\mu ^{-1}(\mathbf{0})/G\) is a stratified symplectic space, and it is isomorphic to the Sjamaar--Lerman reduction \(\mathcal{L}\sslash G_{\mathcal{L}}\), where \(G_{\mathcal{L}}=\{ g\in G:g\mathcal{L}=\mathcal{L} \}\) is the stabiliser of the leaf. The structure is independent of the choice of leaf \(\mathcal{L}\).
\end{theorem}

\begin{proof}
The proof is divided into four steps:

\begin{enumerate}[label=(\roman*)]
    \item The inclusion \(\mu_{\mathcal{L}} ^{-1}(0)\subset \mu ^{-1}(\mathbf{0})\) induces a homeomorphism \(\bar\jmath:\mathcal{L}\sslash G_{\mathcal{L}}\to M \sslash G\).

    \item \(\bar{\jmath}\) maps each piece \((\mathcal{L}\sslash G_{\mathcal{L}})_{(K)}\) onto \((M\sslash G)_{(K)}\), which gives a bijection between the pieces of \(\mathcal{L}\sslash G_{\mathcal{L}}\) and those of \(M\sslash G\). The set \(N_{Z}:=\mu ^{-1}(\mathbf{0})\cap Z_{(K)}\) is a submanifold of \(Z\), the piece\((M\sslash G)_{(K)}\) has a unique smooth structure for which the orbit map \(N_{Z}\to(M\sslash G)_{(K)}\) is a submersion, and \(\bar{\jmath}\) is a diffeomorphism on each piece.

    \item Each piece \((M \sslash G)_{(K)}\) carries a unique two-form whose pullback to \(N_{Z}\) vanishes on the fundamental vector fields of \(G\) and restricts to \(\omega_{\mathcal{L}'}\) on \(N_{Z}\cap \mathcal{L}'\) for every leaf \(\mathcal{L}'\). It is symplectic and \(\bar \jmath\)  carries the Sjamaar--Lerman form of \((\mathcal{L}\sslash G_{\mathcal{L}})_{(K)}\) to it.

    \item The space \((M\sslash G)\) is a stratified symplectic space. The structure is independent of the leaf \(\mathcal{L}\) chosen.
\end{enumerate}

By Lemma~\ref{lem:leafStructure}(iv), the space \((\mathcal{L},\omega_{\mathcal{L}}, G_{\mathcal{L}})\) is Hamiltonian with moment map \(\mu_{\mathcal{L}}\), and therefore Sjamaar--Lerman reduction (Theorem~\ref{thm:SingularReduction}) can be applied.

\medskip
(i) The map \(\bar{\jmath}\) is well defined and continuous as \(G_{\mathcal{L}}\subset G\). It is surjective, as \(\mu ^{-1}(\mathbf{0})=G\cdot\mu ^{-1}_{\mathcal{L}}(0)\), and it is injective due to Lemma~\ref{lem:leafStructure}(ii). The domain is compact and the image is Hausdorff (it is the orbit space of a compact group acting on a Hausdorff space), and so the map \(\bar{\jmath}\) is 
a homeomorphism.

\medskip
(ii) By Lemma~\ref{lem:leafStructure}(ii) and (iii), for \(x,y\in \mu_{\mathcal{L}}^{-1}(0)\), we have that \(G_{x}=(G_{\mathcal{L}})_{x}\), and \(G_{x},G_{y}\) are conjugate in \(G\) if and only if they are conjugate in \(G_{\mathcal{L}}\). Therefore \(\bar{\jmath}\) maps $(\mathcal L\sslash G_{\mathcal L})_{(K)}$ into $(M\sslash G)_{(K)}$. Since \(\bar{\jmath}\) is a bijection, and preserves the conjugation type, every piece of \(M\sslash G\) is the image of a piece of \(\mathcal{L}\sslash G_{\mathcal{L}}\). Setting \(N_{\mathcal{L}}:=\mu ^{-1}_{\mathcal{L}}(0)\cap \mathcal{L}_{(K)}\), we get
\[
    N_{Z}\cap \mathcal{L}=N_{{\mathcal{L}}},\;\;\;\;\;\;N_{Z}=G\cdot N_{\mathcal{L}}=\Psi(G\times_{G_{\mathcal{L}}}N_{\mathcal{L}}).
\]
    
By Theorem~\ref{thm:SingularReduction}, \(N_{\mathcal{L}}\) is a \(G_{\mathcal{L}}\)-invariant submanifold of \(\mathcal{L}\), and its orbit map onto the manifold \(N_{\mathcal{L}} /G_{\mathcal{L}}\) is a submersion. Therefore \(G\times N_{\mathcal{L}}\) is a \(G_{\mathcal{L}}\)-invariant submanifold of \(G\times \mathcal{L}\), its image in \(G\times_{G_{\mathcal{L}}}\mathcal{L}\) is a submanifold, and as \(\Psi\) is a diffeomorphism, \(N_{Z}\)  is a submanifold of \(Z\). The map \(N_{Z}\to N_{\mathcal{L}}/G_{\mathcal{L}}\) given by \(\Psi[g,x]\mapsto G_{\mathcal{L}}\cdot x\), is well defined. 
It is a smooth surjective submersion, since its composition with the submersion \(G\times N_{\mathcal{L}}\to N_{Z}\) is \((g,x)\mapsto G_{\mathcal{L}}\cdot x\). The fibres are the \(G\)-orbits, so it induces the inverse of \(\bar{\jmath}\) on the piece, and the transported smooth structure makes the orbit map a submersion.

\medskip
(iii) Let \(\bar{\omega}\) be the Sjamaar--Lerman form on \(N_{\mathcal{L}} / G_{\mathcal{L}}\), whose pullback on \(N_{\mathcal{L}}\) is \(\omega_{\mathcal{L}}|_{N_{\mathcal{L}}}\), and set \((\omega_{\mathbf{0}})_{(K)}:=(\bar{\jmath}^{-1})^* \bar{\omega}\). Its pullback to \(N_{Z}\), denoted by \(\beta_{Z}\), is \(G\)-invariant and vanishes on the fundamental vector fields, as the orbit map is constant on orbits.
Moreover on \(N_{\mathcal{L}}\) it is \(\omega_{\mathcal{L}}|_{N_{\mathcal{L}}}\). Every leaf is of the form \(\mathcal{L}'=g\mathcal{L}\), with \(N_{Z}\cap g\mathcal{L}=gN_{\mathcal{L}}\), and \(g:(\mathcal{L},\omega_{\mathcal{L}})\to(g\mathcal{L},\omega_{g\mathcal{L}})\) is a symplectomorphism, so by \(G\)-invariance \(\beta_{Z}\) restricts to \(\omega_{\mathcal{L}'}\) on \(N_{Z}\cap \mathcal{L}'\).

Let \(z\in N_{Z}\cap \mathcal{L}'\) and \(\zeta\) such that \(a_{m}(\zeta)\neq 0\). The vector \(\zeta^{Z}(z)\) is tangent to \(N_{Z}\) and transverse to \(\mathcal{L}'\), with \(\dim N_{Z}=1+\dim N_{\mathcal{L}'}=1+\dim(N_{Z}\cap \mathcal{L}'),\) so \(T_{z}N_{Z}=T_{z}(N_{Z}\cap \mathcal{L}')\oplus \mathbb{R}\zeta^Z(z)\). Therefore the form is determined at every point of \(N_{Z},\) and since the orbit map is a submersion, \((\omega_{\mathbf{0}})_{(K)}\) is determined. It is symplectic as \(\bar{\omega}\) is.

\medskip
(iv) The reduced space \(\mathcal{L} \sslash G_{\mathcal{L}}\) is a stratified symplectic space. 
Its decomposition consists of the pieces $(\mathcal L\sslash G_{\mathcal L})_{(K)}$, it carries an atlas \(\mathcal{U}_{\mathcal{L}}\) and a Poisson bivector \(\Lambda_{\mathcal{L}}\) whose restriction to the pieces is the dual of the Sjamaar-Lerman form \(\bar{\omega}_{(K)}\).

\smallskip
\textit{Stratification}. \(\bar\jmath \) is a homeomorphism, so it maps the decomposition of \(\mathcal{L}\sslash G_{\mathcal{L}}\) onto a decomposition of \(M\sslash G\). The depth of a point and the dimension of a piece through it are preserved, so the canonical decomposition of \(M\sslash G\) is the image of that of \(\mathcal{L} \sslash G_{\mathcal{L}}\).

\smallskip
\textit{Smooth structure}. 
We endow \(M\sslash G\) with the smooth structure \(\mathcal{U}=\{ \mathrm{x}\circ \bar{\jmath}^{-1}:\mathrm{x}\in \mathcal{U}_{\mathcal{L}} \}\). Each \(x\circ \bar{\jmath}^{-1}\) is a homeomorphism onto a locally closed set \(\mathrm{x}(U)\). Its restriction to a piece \((M\sslash G)_{(K)}\) is a composition of a diffeomorphism onto a submanifold of \(\mathbb{R}^{n}\) with the inverse of a diffeomorphism. They are trivially compatible as charts, as \(\mathrm{y}\circ \bar{\jmath}^{-1}=H\mathrm{x}\circ \bar{\jmath}^{-1} \Leftrightarrow\mathrm{y}=H\mathrm{x}\). Therefore $\mathcal U$ is a singular atlas, defining a smooth structure, which induces on each piece the smooth structure found in (ii). Clearly \(M \sslash G\) is \((A)\)-regular, as it inherits the charts from \(\mathcal{L}\sslash G_{\mathcal{L}}\).

\smallskip

\textit{Poisson bivector.}
With the smooth structure just defined, $\bar\jmath$ is a stratified
diffeomorphism. Hence $\Lambda:=\bar\jmath_*\Lambda_{\mathcal L}$
is a smooth stratified Poisson bivector on $M\sslash_{\mathbf 0}G$.
By step~(iii), its restriction to each stratum is the inverse of
the corresponding reduced symplectic form.

\smallskip
\textit{Independence of the leaf}. Since a section of \(T(M\sslash G)\otimes T(M\sslash G)\) is determined by its restriction to the strata, \(\Lambda\) is the unique Poisson bivector restricting on each piece to the dual of \((\omega_{\mathbf{0}})_{(K)}\), which by (iii) does not depend on \(\mathcal{L}\). Moreover, by Lemma~\ref{lem:leafStructure}(i), (ii), for \(\mathcal{L}'=g\mathcal{L}\), we have \(G_{\mathcal{L}}=G_{\mathcal{L}'}\), and \\ \(g:\mathcal{L}\to \mathcal{L}'\) is a symplectomorphism with \(g(h\cdot x)=(ghg^{-1})\cdot(g\cdot x)\) and $\langle\mu_{\mathcal L'}(gx),\eta\rangle=\langle\mu_{\mathcal L}(x),\Ad_{g^{-1}}\eta\rangle$. It then induces an isomorphism $\bar g:\mathcal L\sslash G_{\mathcal L}\to\mathcal L'\sslash G_{\mathcal L'}$ of stratified symplectic spaces.
\end{proof}

\subsection{The case of vanishing modular weights}
When all the modular weights vanish, the zero level set of the moment map may meet both the singularity \(Z\) and the symplectic part \(M\setminus Z\). Therefore, the singularity on \(Z\) may give rise to a singular locus in the reduced space. When the action is not free, we will also have a stratified structure on the reduced space.

We will prove that the reduced space in the nonfree case, 
provided the action is free on $Z\cap\mu^{-1}(0)$, is a stratified \(b^m\)-symplectic space, a stratified space which combines stratifications and \(b^m\)-singularities.

\subsubsection{Stratified $b^m$-symplectic spaces}
\begin{definition}\label{def:stratifiedbman}
    A \textit{stratified \(b\)-space} is a stratified space $(X,\mathcal{S})$ with a smooth structure, whose set of depth \(0\) points forms a single stratum $X^\circ$, together with an oriented hypersurface $Z\subset X^\circ$ of the top stratum which is closed as a subset of \(X\).
\end{definition}

For $m>1$ we additionally fix the defining $(m-1)$-jet along $Z\subset X^\circ$. The constructions below use this datum. The resulting stratified $b^m$-tangent object has variable rank across the strata; the word ``bundle'' does not assert that it is a vector bundle over all of $X$.

\medskip
Since \(Z\) is closed in \(X\) and contained in \(X^{\circ}\), the set
\[
    X_{Z}:=X\setminus Z
\]
is an open stratified subspace of \(X\) containing every stratum \(S\neq X^{\circ}\) in its entirety, and its strata are \(X^{\circ}\setminus Z\) together with all the strata of \(X\) other than \(X^{\circ}\). As \(X^{\circ}\setminus Z\) carries no singularity, the identity induces a canonical isomorphism
\begin{equation}\label{eq:canonicalIso}
    \bm T(X^\circ\setminus Z)\;\xrightarrow{\ \sim\ }\;T(X^\circ\setminus Z).
\end{equation}

\begin{definition}\label{def:stratifiedBTangent}
    The \textit{$b^m$-tangent bundle} of a stratified $b$-space $(X,\mathcal{S},Z)$ is the pushout
    \[
        \bm TX:=\bm TX^\circ \ \sqcup_{\,T(X^\circ\setminus Z)}\ TX_{Z}
    \]
    of the two open embeddings $\bm T(X^\circ\setminus Z)\hookrightarrow \bm TX^{\circ}$ and $T(X^\circ\setminus Z)\hookrightarrow TX_{Z}$, taken in the category of topological spaces and glued along the isomorphism \eqref{eq:canonicalIso}.
    Therefore, as a set,
    \begin{equation}\label{eq:bmpart}
        \bm TX=\bm TX^\circ\ \bigsqcup_{S\in \mathcal{S},\;S\neq X^\circ}TS,
    \end{equation}
    and we write $\pi:\bm TX\to X$ for the map induced by the two projections.
\end{definition}

\begin{theorem}\label{thm:stratifiedBTangent}
    Let \((X,\mathcal{S},Z)\) be a stratified \(b\)-space. Then \(\bm TX\) is a stratified space and $\pi :\bm TX\rightarrow X$ is a topological projection if and only if $X$ satisfies Whitney's condition $(A)$. In that case, the $b^m$-stratified tangent space $\bm TX$ carries a canonical weak smooth structure $\mathcal{C}^{\infty}_{\bm\hspace{-0.3em} TX}$, a singular atlas given by the charts \(T\mathrm{x}\), where \(\mathrm{x}\) covers the singular charts of \(X_{Z}\), together with the vector bundle charts of \(\bm TX^{\circ}\), and \(\pi\) is smooth and a morphism of stratified spaces.
\end{theorem}

\begin{proof}
    The first essential observation is that \(X\) is \((A)\)-regular if and only if \(X_{Z}\) is. Whitney's condition is a condition on pairs of strata \(R<S\) at points \(x \in R\): such points lie in strata different from \(X^{\circ}\), and therefore in the open set \(X_{Z}\), and as the condition depends locally on an open neighbourhood of \(x\), it is sufficient to verify it on \(X_{Z}\).

    Assume \(X\) is \((A)\)-regular. Applying Theorem~\ref{thm:PflaumTangent} to the stratified space \(X_{Z}\) with its induced smooth structure, \(TX_{Z}\) is a stratified space with a canonical weak smooth structure, and \(\pi _{|TX_{Z}}:TX_{Z}\to X_{Z}\) is a topological projection. On the other side of the pushout, \(\bm TX^\circ\to X^\circ\) is a vector bundle over a smooth manifold, and therefore a stratified space with a single stratum whose projection is trivially a topological projection. Both structures agree on the overlap \(\pi ^{-1}(X^\circ\setminus Z)\) due to~\eqref{eq:canonicalIso}, and both inclusions into \(\bm TX\) are open.

    We now want to show that \(\bm TX\) is a stratified space. We consider the previous partition~ \eqref{eq:bmpart} of \(\bm TX\) into \(\bm TX^\circ\) and the sets \(TS\), for \(S\neq X^\circ\). It is locally finite due to the local finiteness of \(\mathcal{S}\), as in the smooth case, and the sets \(TS\) are locally closed. The frontier condition, namely that \(TR\subset\overline{TS}\) whenever \(TR\cap\overline{TS}\neq\emptyset\), is fulfilled by \(\bm TX\) if and only if it is fulfilled by \(TX_{Z}\), which it does as it is a stratified space.

    Finally, let $Y\subset X$ and let $v\in \pi^{-1}(\overline{Y})$ with $x=\pi(v)$. If $x\in X_{Z}$, the identity $\pi^{-1}(\overline{Y})=\overline{\pi^{-1}(Y)}$ near $v$ is just Theorem~\ref{thm:PflaumTangent} applied to $X_{Z}$, since $\pi^{-1}(X_{Z})$ is an open neighbourhood of $v$. If $x\in Z$, then $x$ has a neighbourhood contained in $X^{\circ}$, over which $\pi$ is a vector bundle projection, hence open and surjective, and the identity holds there as well. As $X=Z\sqcup X_{Z}$, the map $\pi$ is a topological projection and $\bm TX$ is a stratified space. The weak smooth structure is obtained by taking as atlas the union of the two atlases, compatible on the overlap by~\eqref{eq:canonicalIso}. Smoothness of $\pi$ and the fact that it is a morphism of stratified spaces are local conditions, inherited from the two pieces.

    Conversely, assume that \(\bm TX\) is a stratified space and \(\pi\) a topological projection. Restricting to the open subspace \(\pi ^{-1}(X_{Z})=TX_{Z}\), it is trivially a stratified space and \(\pi _{|TX_{Z}}\) is a topological projection. Therefore, applying Theorem~\ref{thm:PflaumTangent} the space \(X_{Z}\) is \((A)\)-regular, and therefore, due to the prior discussion, \(X\) is \((A)\)-regular too.
\end{proof}
\begin{definition}
   A \textit{stratified $b^m$-symplectic space} is a quadruple
    $(X,\mathcal{S},Z,\Lambda)$, where $(X,\mathcal{S},Z)$ is an
    $(A)$-regular stratified $b$-space, with the fixed defining
    $(m-1)$-jet along $Z$ when $m>1$, and $\Lambda$ is a smooth
    section of the fibrewise exterior square $\bigwedge^2(\bm TX)$
    satisfying the following conditions.
    \begin{itemize}
     \item  Under the canonical identification
        $\bm TX|_{X_Z}\cong TX_Z$, the restriction $\Lambda|_{X_Z}$
        is a stratified Poisson bivector in the sense of
    Definition~\ref{def:PoissonStratified}. Its restriction to
        every stratum $S\neq X^\circ$ is nondegenerate.

        \item  There is a $b^m$-symplectic form $\omega$ on
        $(X^\circ,Z)$ in the
        sense of Definition~\ref{def:bmSymplectic} such that
        $\Lambda|_{X^\circ}=\omega^{-1}$, where the inverse is
        taken in $\bigwedge^2(\bm TX^\circ)$.
    \end{itemize}
     Here smoothness means smoothness in the vector bundle charts
    over $X^\circ$ and smoothness as a stratified bivector over
    $X_Z=X\setminus Z$, using~\eqref{eq:canonicalIso} on the overlap.
\end{definition}

Let $\rho\colon \bm TX\to TX$ be the anchor. On the top stratum
$X^\circ$, it sends a $b^m$-vector field to its underlying ordinary
vector field. On $X_Z=X\setminus Z$, it is the identity under the
identification $\bm TX|_{X_Z}=TX_Z$. These descriptions agree on
$X^\circ\setminus Z$, which is precisely where the two tangent
bundles are identified in the gluing construction.

Applying the exterior square of the anchor to $\Lambda$ gives the
ordinary stratified Poisson bivector
\[
    \pi=(\bigwedge^2\rho)(\Lambda).
\]
If $\dim X^\circ=2n$, then $\Lambda|_{X^\circ}$ has rank $2n$
everywhere as a $b^m$-bivector. The ordinary bivector
$\pi|_{X^\circ}$ has rank $2n$ off $Z$ and rank $2n-2$ along $Z$.

\subsection{The reduction theorem}
As in the rest of the paper, we will assume that \(G\) is a compact connected Lie group acting on a \(b^m\)-symplectic manifold \((M^{2n},\;Z,\omega)\) in a \(b^m\)-Hamiltonian way, with a \(G\)-equivariant moment map \(\mu\). 
Here we assume $a_{j,Z_i}=0$ for every $j$ on every component $Z_i$, so that the ordinary level below is defined on all of $M$.
Moreover, we will assume that \(G\) acts freely on \(\mu ^{-1}(0)\cap Z\).

As the modular weights vanish, the moment map is smooth across \(Z\), $\mu:M\to\mathfrak g^*$.
The proof of the theorem will consist of separating \(M\) into two open sets, one symplectic and one \(b^m\)-symplectic, in which we can apply the results of~\cite{sjamaar1991stratified} and~\cite{matveeva2023Reduction} respectively, and gluing the resulting spaces. 
All quotients below use this ordinary zero level.

\begin{lemma}\label{lem:singularityNeighbourhood}
    Let \(P^{\circ}\) be the set of points of \(\mu ^{-1}(0)\) with trivial stabiliser. The set
    \[
        U:=M\setminus(\mu ^{-1}(0)\setminus P^{\circ})
    \]
    is a \(G\)-invariant open neighbourhood of \(Z\), and \(G\) acts freely on \(\mu ^{-1}(0) \cap U=P^{\circ}\).
\end{lemma}

\begin{proof}
    By the (smooth) slice theorem for actions of compact Lie groups~\cite{introductionEBredon}, which we can apply on all of \(M\), every point has a neighbourhood in which all stabilisers are conjugate to subgroups of its own stabiliser, and therefore \(P^{\circ}\) is open in \(\mu ^{-1}(0)\). This means that \(\mu ^{-1}(0)\setminus P^\circ\) is closed as a subset of the closed set \(\mu ^{-1}(0)\), and therefore is closed in \(M\), and it is \(G\)-invariant. Therefore \(U\) is open, and contains \(Z\), as all points \(z\) of \(Z\) in \(\mu ^{-1}(0)\) are in \(P^{\circ}\) by assumption.
\end{proof}

\begin{theorem}[Singular \(b^m\)-reduction with vanishing modular weights]
\label{redweight0}
Let \(G\) be a compact connected Lie group acting in a \(b^m\)-Hamiltonian
way on a \(b^m\)-symplectic manifold \((M^{2n},Z,\omega)\) with equivariant
moment map \(\mu\colon M\to\fg^*\). Assume that all modular weights vanish
on every component of \(Z\) and that \(G\) acts freely on
\(Z\cap\mu^{-1}(0)\).  Let \(C\) be a connected component of \(\mu^{-1}(0)\) meeting \(Z\),
and let \(q\colon\mu^{-1}(0)\to M\sslash G\) be the quotient map. Set
\[
    \mathcal C:=q(C)=C/G,
    \qquad
    Z_{\mathcal C}:=q(C\cap Z)=(C\cap Z)/G.
\]
Then \(\mathcal C\) is a connected component of \(M\sslash G\) and carries
a stratified \(b^m\)-symplectic structure with critical hypersurface
\(Z_{\mathcal C}\). Its orbit-type strata are the connected components
of the pieces \((C\cap M_{(K)})/G\).

The top stratum is the free locus
\(
    \mathcal C^\circ=(C\cap M_{(e)})/G.
\)
It contains \(Z_{\mathcal C}\) and carries a \(b^m\)-symplectic form
\(\omega_{\mathrm{red}}\) characterised by $   (q^\circ)^*\omega_{\mathrm{red}}=i^*\omega$ ,
where \(q^\circ\colon C\cap M_{(e)}\to\mathcal C^\circ\) is the
restriction of \(q\) and \(i\colon C\cap M_{(e)}\hookrightarrow M\)
is the inclusion.

\end{theorem}

\begin{proof}
\textit{A two set covering.} The reduced space \(M\sslash G\) is Hausdorff, as \(G\) is compact. The orbit map is closed, so \(Z_{red}=(\mu ^{-1}(0)\cap Z) /G\) is closed. We consider the two open sets
\[
    X=(\mu ^{-1}(0)\cap U) /G,\;\;\;\;Y=(\mu ^{-1}(0)\setminus Z) / G = (M \sslash G)\setminus Z_{red},
\]
which cover \(M\sslash G\) as \(Z\subset U\).

By Lemma~\ref{lem:singularityNeighbourhood}, \(G\) acts freely on the level set of the \(b^m\)-Hamiltonian space \(U\) with vanishing modular weights, so by the results of ~\cite{matveeva2023Reduction}, \(X\) is a \(b^m\)-symplectic manifold with critical set \(Z_{red}\) and \(b^m\)-symplectic form \(\omega_{1}\), satisfying \(q^*\omega_{1}=\omega|_{\mu ^{-1}(0)\cap U}\).

\(Y\) is the Sjamaar--Lerman reduced space of the symplectic \(G\)-Hamiltonian space \((M\setminus Z,\omega)\). It is a stratified symplectic space in the sense of Definition~\ref{def:PoissonStratified}, stratified by orbit types,  with Sjamaar--Lerman symplectic forms on each stratum characterized by the fact that their pullback \(\mu ^{-1}(0)\cap M_{(K)}\setminus Z\) is the restriction of \(\omega\), and all are induced by a stratified Poisson bivector \(\Lambda_{Y}\). In particular, \(Y\) is \((A)\)-regular.

The overlap \(X\cap Y=(P^\circ\setminus Z) /G\) consists of free orbits, so it is an open subset of the piece of \(Y\) corresponding to free orbits.  On it, \(\omega_{1}\) and the Sjamaar--Lerman symplectic form both pull back to \(\omega|_{P^{\circ}\setminus Z}\), so they coincide. Therefore, \(\mathcal{C}^\circ=(\mathcal{C}\cap X)\cup(\mathcal{C}^\circ\cap Y)\) is a manifold, and the Sjamaar--Lerman form glues to a \(b^m\)-symplectic form \(\omega_{red}\) on \(\mathcal{C}^\circ\) with critical set \(Z_{\mathcal{C}}\subset X\).

\smallskip
\textit{\(\mathcal{C}\) is a connected component.} \(\mathcal{C}=q(C)\) is connected and closed, as \(C=q^{-1}(\mathcal{C})\) is connected and closed. Let 
$\mathcal C\subseteq\mathcal C'$ be the connected component of \(M\sslash G\) containing \(\mathcal{C}\). The restriction \(q:q^{-1}(\mathcal{C}')\to \mathcal{C}'\) is a closed surjection, as \(q\) is closed and \(q^{-1}(\mathcal{C}')\) is closed and saturated. Its fibres, the \(G\)-orbits, are connected. Hence, \(q^{-1}(\mathcal{C}')\) is connected, as if it were the union of two disjoint nonempty closed sets, each connected fibre would lie entirely in one of them, so they would be saturated, and their images would be two disjoint nonempty closed sets covering \(\mathcal{C}'\). Therefore, \(q^{-1}(\mathcal{C}')=C\) and \(\mathcal{C}'=\mathcal{C}\). Lastly, \(M\sslash G\) is locally connected as both \(X\) and \(Y\) are locally connected by their respective reduction theories. Therefore the connected components, in particular \(\mathcal{C}\), are open and closed.

\smallskip
\textit{The singularities from nontrivial stabilisers are
disjoint from the singular set $Z$ of the 2-form}. Let \(S=\mathcal{C}_{(K)}\), with \((K)\neq(e)\). For \(x_{k}\to x\) with \(G_{x_{k}}\) conjugate to \(K\), then by the slice theorem \(G_{x_{k}}\) is conjugate to a subgroup of \(G_{x}\) for all sufficiently large \(k\), and therefore \(G_{x}\neq \{ e \}\). This implies \(\bar{S}\) does not meet the set of free orbits, and in particular \(\bar{S}\subset Y\), and \(\bar{S}\cap \mathcal{C}^\circ=\emptyset\), hence \(\bar{S}\cap Z_{red} = \emptyset\).

\smallskip
\textit{The top stratum is dense.} Let \(D\) be a connected component of \(\mathcal{C}\cap Y\). It is open in \(\mathcal{C}\), and it is not closed, as \(\mathcal{C}\) is connected and \(\mathcal{C}\setminus Y={Z}_{\mathcal{C}}\neq\emptyset\) so $\mathcal C \cap Y \neq
\mathcal C$. Therefore \(\bar{D}\) meets \(Z_{\mathcal{C}}\subset X\). Since \(X\) consists of free orbits and it is open, \(D\) must contain free orbits. As \(D\) is a connected component of the Sjamaar--Lerman reduced space \(Y\), it has a unique open stratum, which is connected and dense in \(D\). The free part of \(D\) is open and nonempty, and therefore is the dense connected stratum. Hence \(\mathcal{C}^\circ \cap D\) is dense in \(D\). Lastly, \(\mathcal{C}\cap Y\) is dense in \(\mathcal{C}\), because \(Z_{\mathcal{C}}\) is a hypersurface of the manifold \(\mathcal{C}\cap X\), and therefore \(\mathcal{C}^\circ\) is dense in \(\mathcal{C}\).

To prove connectedness, suppose that $\mathcal C^\circ=A\sqcup B$
is a separation. By density, $\mathcal C=\overline A\cup\overline B$,
where closures are taken in $\mathcal C$. These closures are disjoint
on the open set $\mathcal C^\circ$. Every point outside
$\mathcal C^\circ$ lies in an open component $D$ of $\mathcal C\cap Y$.
Since $D\cap\mathcal C^\circ$ is connected, it lies entirely in $A$
or entirely in $B$. Thus the closures are disjoint on $D$ as well.
This contradicts the connectedness of $\mathcal C$.

\smallskip
\textit{Decomposition and top stratum.}
The pieces are locally closed and locally finite, as they are so in \(Y\), and \(\mathcal{C}\cap X\subset \mathcal{C}^{\circ}\) is open. For the frontier condition, let \(R\cap \bar{S}\neq\emptyset\). If \(R,S\neq \mathcal{C}^{\circ}\), then \(\bar{S}\subset Y\) and the condition holds in \(Y\). If \(S=\mathcal{C}^{\circ}\), \(R\subset \overline{\mathcal{C}^{\circ}}=\mathcal{C}\). The case \(R=\mathcal{C}^{\circ}\neq S\) cannot occur. Since \(\mathcal{C}^{\circ}\) is dense, it is the top stratum.

\smallskip
\textit{Smooth structure.} On \(\mathcal{C}\cap Y\) we take the singular atlas provided by the reduction and on \(\mathcal{C}\cap X\) the charts of the manifold \(X\). It is easy to check that they are compatible. They form a singular atlas, and \((\mathcal{C},\mathcal{S},Z_{\mathcal{C}})\) is a stratified \(b\)-space: \(Z_{\mathcal{C}}\) is a hypersurface of the top stratum and is closed as a subset of \(\mathcal{C}\), and oriented as the critical set of the \(b^m\)-symplectic manifold \(\mathcal{C}^{\circ}\). 
Every point on a lower stratum lies in the open set $Y$, where Whitney $(A)$-regularity is already known. Points of $Z_{\mathcal C}$ have neighbourhoods contained entirely in the smooth free quotient $X$, so no pair of incident distinct strata occurs there. Hence $\mathcal C$ is $(A)$-regular.

\smallskip

\textit{The reduced $b^m$-bivector.}
Let $\omega_1$ be the reduced $b^m$-symplectic form on the free
quotient $X$, and let $\Lambda_X=\omega_1^{-1}$ be its inverse in
$\bigwedge^2(\bm TX)$. On $Y$, let $\Lambda_Y$ be the
Sjamaar--Lerman bivector.

The overlap $X\cap Y$ consists of the free orbits outside $Z$.
To compare the two bivectors there, we use the anchor
$\rho:\bm TX\to TX$, induced by viewing a $b^m$-vector field
as an ordinary vector field. Since $X\cap Y$ is disjoint from
the reduced critical hypersurface, $\rho$ is an isomorphism
on the overlap. Thus $(\bigwedge^2\rho)(\Lambda_X)$ and
$\Lambda_Y$ are both ordinary bivectors there. Their corresponding
symplectic forms agree because both pull back under the quotient
submersion to the same restriction of $\omega$. Hence
\[
  (\bigwedge^2\rho)(\Lambda_X|_{X\cap Y})
  = \Lambda_Y|_{X\cap Y}.
\]

Restricting to $\mathcal C\cap X$ and $\mathcal C\cap Y$, we therefore
obtain a smooth section
\[
  \Lambda\in\Gamma\!\left(\bigwedge^2(\bm T\mathcal C)\right).
\]
On $\mathcal C^\circ$ it is the inverse of $\omega_{\mathrm{red}}$
in the $b^m$-tangent bundle, and on each lower stratum it is the
inverse of the Sjamaar--Lerman form. Writing $\mathcal S$ for the
stratification by connected orbit-type pieces, we conclude that
$(\mathcal C,\mathcal S,Z_{\mathcal C},\Lambda)$ is a stratified
$b^m$-symplectic space.

\end{proof}

\begin{remark}
    No properness of $\mu$ is assumed in Theorem~\ref{redweight0}. Compactness of $G$ ensures properness of the action and closedness of the quotient map. The principal-stratum argument uses the componentwise statement in~\cite[Remark~5.10]{sjamaar1991stratified}; these are distinct uses of properness and connectedness. Components of the quotient which do not meet $Z_{\mathrm{red}}$ are ordinary stratified symplectic spaces.
\end{remark}

\section{Examples}
\label{sec:examples}
The examples in this section address two questions: whether the singularity of a $b^m$-symplectic form survives reduction and, if it does, how it is positioned relative to the orbit-type singularities of the quotient. These singularities are of different natures. The first is the pole of $\omega$ along $Z$, while the second arises from a jump in the stabiliser and produces singular points of the quotient space.
 
We recall the two settings. If the highest modular weight is nonzero and $Z$ is compact and connected with compact leaves, Theorem~\ref{thm:transverse} describes reduction at the formal level $\mathbf 0$, which lies inside $Z$. The pole disappears, and the quotient is the Sjamaar--Lerman reduction of a leaf by its full stabiliser; no freeness of the action on the level set is required. If all modular weights vanish, the moment map is smooth, and Theorem~\ref{redweight0} describes reduction at the ordinary zero level. The action must be free on $Z\cap\mu^{-1}(0)$, but nonfree orbits are allowed elsewhere on the level set, and $Z$ need not be compact. Each component of the quotient that meets $Z$ then has a $b^m$-symplectic top stratum and symplectic lower strata. The critical hypersurface survives \emph{inside the top stratum} and is never itself an orbit-type stratum.
 
Throughout this section dimensions are real, and strata are connected components of orbit-type pieces. When a quotient is described algebraically, the description refers to its underlying topological space; its smooth structure is always the one given by invariant smooth functions. A subscript on a factor indicates its coordinate; for instance, $(-\varepsilon,\varepsilon)_f$ denotes the interval $-\varepsilon<f<\varepsilon$ with coordinate $f$.
 
\subsection{Nonzero weight: a finite leaf stabiliser}
 
\begin{example}[A football quotient for every $m\geq1$]\label{ex:spindle} Our first example shows why Theorem~\ref{thm:transverse} must be formulated with the full stabiliser of a leaf rather than with its identity component.
Let $(S^2,\sigma)$ be a symplectic sphere, let $\rho$ be a $\sigma$-preserving rotation of order $k\ge2$, and define
\[
 Z=(S^1\times S^2)/\langle(\theta,y)\mapsto
       (\theta+2\pi/k,\rho y)\rangle,
 \qquad M=(-\varepsilon,\varepsilon)_f\times Z.
\]

Since the cyclic group acts freely, $Z$ is a smooth compact three-manifold. In fact, $Z$ is diffeomorphic to $S^1\times S^2$, since $\rho$ is isotopic to the identity.
For any integer $m\geq1$, the form
\[
 \omega_m=\frac{df}{f^m}\wedge d\theta+\sigma
\]
on $(-\varepsilon,\varepsilon)_f\times S^1\times S^2$ is invariant under the cyclic action, because $\rho^*\sigma=\sigma$. It therefore descends to a $b^m$-symplectic form on $M$, with the defining $(m-1)$-jet specified by the global coordinate $f$.
 
Let $G=S^1$ act by translation in $\theta$. With our sign convention, the generator $X=\partial_\theta$ satisfies
\[
 \iota_X\omega_m=-\frac{df}{f^m}=d\mu_m,\qquad
 \mu_m(f)=
 \begin{cases}
  -\log|f|,&m=1,\\[1mm]
  \displaystyle\frac{1}{(m-1)f^{m-1}},&m>1.
 \end{cases}
\]
Hence the highest modular weight is $a_m(X)=1$, the lower weights vanish, and $\mathfrak h=\ker a_m=0$. Since $Z$ is compact and connected with compact leaves, Theorem~\ref{thm:transverse} applies for every $m\geq1$. As $\mathfrak h=0$, the level $\mu^{-1}(\mathbf 0)$ is all of $Z$; it should not be confused with the zero set of the function $\mu_m$.
 
The leaf through $\theta=0$ is a copy of $S^2$. A translation by $t$ maps this leaf to itself if and only if $t\in(2\pi/k)\mathbb Z$, in which case it acts on the leaf by a power of $\rho$. Hence $G_{\mathcal L}\cong\mathbb Z_k$, and Theorem~\ref{thm:transverse} yields $M\mathbin{\sslash}_{\mathbf0}S^1\cong S^2/\mathbb Z_k.$
 
This quotient is the orbifold sphere with two cone points of order $k$, often called a \emph{football}. Its open stratum is a symplectic surface with the form induced by $\sigma$, and its two point strata, which carry the zero form, are the images of the poles of the leaf, namely the fixed points of $\mathbb Z_k$. Accordingly, the points of $Z$ lying over the open stratum have trivial stabiliser in $G$, whereas those lying over the cone points have stabiliser $\mathbb Z_k$. Neither the quotient nor its reduced forms depend on $m$: the pole is removed entirely, and only the geometry of the leaf modulo $\mathbb Z_k$ remains.
 
Replacing $G_{\mathcal L}=\mathbb Z_k$ by its identity component would yield the smooth sphere $S^2$, losing both cone points together with the exceptional orbit type $\mathbb Z_k$. 
\end{example}

\subsection{Zero weights: the \texorpdfstring{$b^m$}{bm}-cotangent bundle of the rotating plane}
 
\begin{example}[A radial pole in the zero-angular-momentum quotient]\label{ex:radial-bm-cotangent}
We adapt the rotating-plane example of Lerman--Montgomery--Sjamaar~\cite{LMSExamples} by placing a pole over the unit circle. Fix $m\geq 1$ and let $M={}^{b^m}T^*\mathbb{R}^2$ be the $b^m$-cotangent bundle associated with the unit circle $\Sigma=\{q\in\mathbb{R}^2:|q|=1\}$ and the defining function $t=|q|^2-1$. Its critical hypersurface $Z$ is the preimage of $\Sigma$ under the bundle projection. Near $\Sigma$ we write a $b^m$-covector as $p_t\,dt/t^m+p_\varphi\,d\varphi$, where $\varphi$ is the polar angle; in these coordinates the tautological $b^m$-one-form and the symplectic form are
\[
  \lambda=p_t\frac{dt}{t^m}+p_\varphi\,d\varphi,
  \qquad
  \omega=-d\lambda
  =\frac{dt}{t^m}\wedge dp_t+d\varphi\wedge dp_\varphi .
\]
This is the order-$m$ version of the canonical $b$-cotangent model (see~\cite[Section~3.4.1]{KiesenhoferMirandaCotangent}). Away from $Z$, the $b^m$-cotangent bundle is canonically identified with the ordinary cotangent bundle, and $\omega$ with its canonical symplectic form.
 
We lift the standard rotation action of $G=\mathrm{SO}(2)$ to $M$. With the convention $\iota_{\xi_M}\omega=d\mu$, the moment map evaluates a $b^m$-covector on the infinitesimal rotation of the base; near $Z$ it is given by $\mu=p_\varphi$, so all modular weights vanish. The action is free over every $q\neq0$, in particular on $Z\cap\mu^{-1}(0)$. Over $q=0$, where the $b^m$-cotangent bundle coincides with the ordinary one, the only point with nontrivial stabiliser is the zero covector, which is fixed by $G$, and hence $0$ is a singular value of $\mu$. Fibrewise dilation retracts $\mu^{-1}(0)$ onto the zero section, so the zero level is connected and Theorem~\ref{redweight0} applies.
 
To identify the quotient, we use the horizontal axis, with coordinate $s$, as a cross-section. Over $q\neq0$ the equation $\mu=0$ forces the covector to be radial, while over $q=0$ every covector can be rotated onto the horizontal cotangent line. Along the axis, radial $b^m$-covectors admit the global frame $ds/(s^2-1)^m$, which is smooth and nonvanishing as a $b^m$-covector, including at $s=\pm1$. Denoting by $u$ the coefficient with respect to this frame, rotation through $\pi$ acts by $(s,u)\mapsto(-s,-u)$, and every $G$-orbit in the zero level meets the cross-section in exactly one orbit of this involution. Since the cross-section is closed in the zero level and $G$ is compact, the induced bijection of quotients is a homeomorphism, and
\[
  \mu^{-1}(0)/G \cong \mathbb{R}^2/\{\pm 1\}.
\]
The quotient therefore has a two-dimensional principal stratum and a single point stratum, the vertex. Near the vertex, its smooth structure and reduced form coincide with those of the ordinary rotating-plane quotient.
 
Near the reduced critical set, setting $p_\varphi=0$ and dividing by rotations gives
\[
  \omega_{\mathrm{red}}=\frac{dt}{t^m}\wedge dp_t .
\]
The reduced critical set is the line $t=0$, parametrised by $p_t$; it is the common image of the two lines $s=\pm1$ of the cross-section. It is closed in the quotient and lies entirely in the principal stratum, away from the vertex, which carries the zero form.
\end{example}
 
\begin{remark} The twisted cotangent lift of Kiesenhofer and Miranda~\cite[Section~3.4.2]{KiesenhoferMirandaCotangent} illustrates what can fail without the freeness hypothesis. On $T^*(S^1\times\mathbb{R}^2)$, replace the term $a\,d\theta$ in the Liouville form by $F_m(a)\,d\theta$, where
\[
  F_m(a)=
  \begin{cases}
    \log|a|, & m=1,\\[2pt]
    \dfrac{a^{1-m}}{1-m}, & m>1.
  \end{cases}
\]
Reduction at zero by rotations of the plane alone yields $T^*S^1\times(\mathbb{R}^2/\{\pm 1\})$, and the lower orbit-type surface lying over the vertex inherits the form $d\theta\wedge da/a^m$. The pole therefore meets this lower stratum along its zero section, precisely because the reducing group fixes the corresponding points of the original space. In Example~\ref{ex:radial-bm-cotangent}, by contrast, the critical hypersurface lies over the unit circle, where the rotation action is free.
\end{remark}

\subsection{Zero weights: a pole and a conifold vertex remain separated}
 
\begin{example}[The conifold with a surviving critical hypersurface]
\label{ex:conifold}
In this example the quotient has both a pole and a genuine orbit-type
singularity, and the two remain apart. Let $G=S^1$ act on $\mathbb C^2_u\oplus\mathbb C^2_v$, equipped with the standard symplectic form $\omega_0$, by
\[
 e^{it}\cdot(u,v)=(e^{it}u,e^{-it}v),
\]
with moment map
\[
 \mu(u,v)=\frac12(\|v\|^2-\|u\|^2).
\]
Every nonzero point has trivial stabiliser, and the origin is fixed.
 
\smallskip\noindent\textbf{The ordinary quotient.}
On the level set $\mu=0$, taking the invariant matrix $W=uv^{\mathsf T}$ identifies the quotient
\[
 K=\mathbb C^4\mathbin{\sslash}_0S^1
 \]
 with the variety
 \[
 \{W\in\operatorname{Mat}_{2\times2}(\mathbb C):\det W=0\}.
\]
Indeed, a rank-one matrix factors as $W=uv^{\mathsf T}$, uniquely up to $(u,v)\mapsto(\lambda u,\lambda^{-1}v)$ with $\lambda\in\mathbb C^*$; the condition $\|u\|=\|v\|$ fixes $|\lambda|$ and leaves exactly one circle orbit. If $W=0$, then $u=0$ or $v=0$, and $\|u\|=\|v\|$ forces $u=v=0$. Finally, the identity $\|W\|=\|u\|\|v\|$ shows that this correspondence is proper. The quotient thus consists of a six-dimensional stratum $K^*=K\setminus\{o\}$ and a point stratum $o=[0]$. We denote by $\sigma_K$ the reduced form on $K^*$.
 
The vertex is a genuine topological singularity, and not merely a singularity of the smooth structure. Its link in $K$ is $L=(S^3\times S^3)/S^1$, where the circle acts with opposite weights on the two factors; in fact, $L\cong S^2\times S^3$. The homotopy exact sequence of the fibration $S^1\to S^3\times S^3\to L$, together with the Hurewicz theorem, gives $H_2(L)\cong\mathbb Z$. Since $H_3(K,K\setminus\{o\})\cong\widetilde H_2(L)\neq0$, the vertex has nonzero local homology in degree three, whereas the local homology of a six-manifold at any point is concentrated in degree six.
 
\smallskip\noindent\textbf{Adding a pole in the free locus.}
Now fix $m\ge1$, let $B=(-1,1)_f\times S^1_\theta$ with $Z_B=\{0\}\times S^1$, and consider the $b^m$-symplectic manifold
\[
 M=(B\times\mathbb C^4)\setminus(Z_B\times\{0\}),
 \qquad \omega=\frac{df}{f^m}\wedge d\theta+\omega_0.
\]
The same circle acts on the factor $\mathbb C^4$ alone and leaves $(f,\theta)$ fixed, so the moment map is still $\mu$ and all modular weights vanish. The deleted set $Z_B\times\{0\}$ consists precisely of the nonfree points on the critical hypersurface; the fixed points with $f\neq0$ remain. Hence Theorem~\ref{redweight0} applies, and the zero-level quotient, which is connected, is
\[
 Q=(B\times K)\setminus(Z_B\times\{o\}).
\]
Its strata and reduced forms are listed below:
\[
 \begin{array}{c|c|c}
 \text{stratum}&\dim&\text{form}\\\hline
 B\times K^*&8&df/f^m\wedge d\theta+\sigma_K\\
 (-1,0)\times S^1\times\{o\}&2&df/f^m\wedge d\theta\\
 (0,1)\times S^1\times\{o\}&2&df/f^m\wedge d\theta.
 \end{array}
\]
Stabilisers are trivial on the top stratum and equal to $S^1$ on the two lower strata. The critical hypersurface $Z_Q=Z_B\times K^*$ is closed in $Q$ and contained in the top stratum, so the pole and the conifold vertex never meet.
 
\smallskip\noindent\textbf{What fails without the deletion?}
Without the deletion, the quotient of $B\times\mathbb C^4$ is $B\times K$. The action is then no longer free on the critical part of the zero level, and the lower stratum $B\times\{o\}$ carries a pole along $f=0$. This quotient lies outside the scope of Theorem~\ref{redweight0}.
\end{example}
 
\subsection{A mechanical example: a McGehee end and a finite region orbit-type singularity}
 
\begin{example}[The planar softened three-body problem]
\label{ex:nbody-stratified}\label{ex:nbody-mcgehee}
This example realises the conifold singularity of Example~\ref{ex:conifold} in a reduced space arising in mechanics. Here the pole is produced not by an auxiliary cylinder but by 
a coordinate transformation, involving the size of the triangle formed by the three bodies, that brings infinity to a hypersurface at finite distance.
 
\smallskip\noindent\textbf{The physical model and the group.}
Consider three labelled bodies in the plane with positions $q_i\in\mathbb C$ and positive masses $m_i$. We identify the plane with $\mathbb C$, so that multiplication by $i$ is rotation through $\pi/2$. Denote by $P_i\in\mathbb R^2$ the momenta of the bodies and set
\[
 m_{12}=m_1+m_2,\qquad m_{123}=m_1+m_2+m_3.
\]
We first impose zero total momentum, $P_1+P_2+P_3=0$, and then quotient by simultaneous translations of the $q_i$ by placing the centre of mass at the origin:
\[
 q_{\rm cm}:=\frac{m_1q_1+m_2q_2+m_3q_3}{m_{123}}=0.
\]
This removes the translational degrees of freedom in both positions and momenta.
 
We next pass to mass-normalised Jacobi coordinates (see Montgomery~\cite{MontgomeryShapeSphere}). The unnormalised Jacobi coordinates are the two relative positions
\[
 a=q_1-q_2,\qquad
 b=q_3-\frac{m_1q_1+m_2q_2}{m_{12}},
\]
namely the separation of the first pair and the position of the third body relative to the centre of mass of that pair. Setting
\[
 \mu_1=\frac{m_1m_2}{m_{12}},\qquad
 \mu_2=\frac{m_3m_{12}}{m_{123}},\qquad
 z_1=\sqrt{\mu_1}\,a,\quad z_2=\sqrt{\mu_2}\,b,
\]
we obtain the \emph{mass-weighted} Jacobi coordinates $z=(z_1,z_2)$. Together with their conjugate momenta $p=(p_1,p_2)$, they identify the translation-reduced phase space with the real cotangent bundle $T^*_{\mathbb R}\mathbb C^2\cong\mathbb R^8$, on which the internal kinetic energy is $\frac12\|p\|^2$.
 
Since $q_{\rm cm}=0$, the positions are recovered as
\[
 \begin{aligned}
 q_1(z)&=\frac{m_2}{m_{12}}\frac{z_1}{\sqrt{\mu_1}}
             -\frac{m_3}{m_{123}}\frac{z_2}{\sqrt{\mu_2}},\\
 q_2(z)&=-\frac{m_1}{m_{12}}\frac{z_1}{\sqrt{\mu_1}}
             -\frac{m_3}{m_{123}}\frac{z_2}{\sqrt{\mu_2}},\\
 q_3(z)&=\frac{m_{12}}{m_{123}}\frac{z_2}{\sqrt{\mu_2}}.
 \end{aligned}
\]
On the full eight-dimensional phase space we consider the smooth \emph{softened Hamiltonian}
\[
 H_\delta(z,p)=\frac12\|p\|^2-
 \sum_{i<j}\frac{m_im_j}{\sqrt{|q_i(z)-q_j(z)|^2+\delta^2}},
 \qquad\delta>0,
\]
where the parameter $\delta$ removes the collision singularity of the Newtonian potential.
 
\medskip
We reduce by the rotation group $G=SO(2)\cong S^1$, acting by the cotangent lift
\[
 e^{it}\cdot(z,p)=(e^{it}z,e^{it}p).
\]
Here covectors are identified with vectors by means of the real Euclidean metric, and all pairings are real:
\[
 \langle p,v\rangle_{\mathbb R}
 =\operatorname{Re}\sum_{\alpha=1}^{2}\overline{p_\alpha}v_\alpha,
 \qquad
 \lambda=\langle p,dz\rangle_{\mathbb R},\quad \omega_0=-d\lambda.
\]
Identifying $\mathfrak{so}(2)^*$ with $\mathbb R$ via the generator $z\mapsto iz$, the moment map is the angular momentum
\[
 J(z,p)=\langle p,iz\rangle_{\mathbb R}
       =\operatorname{Im}\sum_{\alpha=1}^{2}\overline{z_\alpha}p_\alpha .
\]
In real coordinates $z_\alpha=x_\alpha+iy_\alpha$ and $p_\alpha=\xi_\alpha+i\eta_\alpha$, it reads $J=\sum_\alpha(x_\alpha\eta_\alpha-y_\alpha\xi_\alpha)$.
 
A nontrivial rotation fixes only the point $z=p=0$, and the action is free elsewhere, including at nonzero collinear configurations. Hence the zero level consists of one fixed point together with free orbits.
 
\smallskip\noindent\textbf{Collision circles and radial coordinates.}
For $z\ne0$ we write $z=rs$ with $r=\|z\|>0$ and $s\in S^3$. In the centred configuration space the three binary-collision loci are the complex lines
\[
 \begin{array}{c|c}
 q_1=q_2 & a=0\\
 q_1=q_3 & b=(m_2/m_{12})a\\
 q_2=q_3 & b=-(m_1/m_{12})a,
 \end{array}
 \qquad a=\frac{z_1}{\sqrt{\mu_1}},\quad
 b=\frac{z_2}{\sqrt{\mu_2}}.
\]
Each of them meets the unit sphere in a circle $C_{ij}=\{s\in S^3:q_i(s)=q_j(s)\}$, and these three circles are pairwise disjoint because the lines meet only at the origin. Set
\[
 S_*=S^3\setminus(C_{12}\cup C_{13}\cup C_{23}).
\]
These circles lie in the normalised \emph{configuration} space; the corresponding collision sets in phase space allow arbitrary momenta. In the softened model, collisions at finite distance cause no difficulty, so these directions are removed only from the chart used to attach infinity.
 
On the open set where $r>0$ and $s\in S_*$, with $p$ arbitrary, we again identify tangent and cotangent vectors via the Euclidean metric and set
\[
 p_r=\langle p,s\rangle_{\mathbb R},\qquad
 \pi=r(p-p_rs)\in T_s^*S_*.
\]
The vector $p-p_rs$ is orthogonal to $s$, and the factor $r$ makes $\pi$ the momentum canonically conjugate to the sphere coordinate $s$:
\[
 dz=s\,dr+r\,ds,\qquad
 \lambda=\langle p,dz\rangle_{\mathbb R}
        =p_r\,dr+\pi(ds)=p_r\,dr+\lambda_S.
\]
This is therefore a cotangent change of coordinates, with
\[
 \omega_0=dr\wedge dp_r+\omega_S,\qquad
 \omega_S=-d\lambda_S,\qquad
 J=r\langle p,is\rangle_{\mathbb R}=\pi(is),
\]
where the last equality uses $\langle s,is\rangle_{\mathbb R}=0$. Note that $s$ still records the orientation of the triangle in the plane; the shape modulo rotations appears only after reduction by $SO(2)$.
The quotient of $S^3$ by the rotation action $s\mapsto e^{it}s$ is the Hopf fibration
$S^3\to S^3/S^1=\mathbb{CP}^1\cong S^2$, given explicitly by
\[
 s\longmapsto\bigl(|s_1|^2-|s_2|^2,\;2\operatorname{Re}(\overline{s_1}s_2),\;2\operatorname{Im}(\overline{s_1}s_2)\bigr).
\]
Its image is the \emph{shape sphere} of Montgomery~\cite{MontgomeryShapeSphere}, each point of which represents an oriented triangle up to translation, rotation and scaling. The last coordinate is proportional to the signed area of the triangle, so the equator consists of the collinear configurations. When the three masses are equal,
the poles represent the two orientations of the equilateral triangle. Since each collision line is a complex line, each collision circle $C_{ij}$ is a Hopf fibre and maps to a single point $c_{ij}$ on the equator. We denote the shape sphere by $\mathbb S$, to avoid confusion with the stratifications of Section~2.

\smallskip\noindent\textbf{Bringing infinity to a hypersurface.}
We now change the radial coordinate, leaving its conjugate momentum and the shape momenta unchanged. The idea of adjoining an invariant set at infinity goes back to McGehee~\cite{McGeheeInfinity1973}; the substitution used here and its interpretation as a $b^3$-symplectic structure appear, among other places, in~\cite{kiesenhoferMirandaScott}, \cite[Section~5]{DKMMcGehee} and~\cite[Section~4]{Invitation}. Those works treat restricted three-body models; here we apply the same substitution to the size of the triangle in the full softened problem.
 
Setting $r=2/x^2$ and keeping $p_r$, $s$ and $\pi$ unchanged, we obtain the symplectic form
\[
 {\ \omega=-4\frac{dx}{x^3}\wedge dp_r+\omega_S.\ }
\]
It extends as a $b^3$-symplectic form to the collar $(-\varepsilon,\varepsilon)_x\times\mathbb R_{p_r}\times T^*S_*$, with defining two-jet given by $x$. The original large-radius region corresponds to $x>0$; the side $x<0$ is added only so that the structure extends smoothly across $x=0$. The hypersurface $x=0$ represents $r=\infty$ and is unrelated to total collision, which occurs at $r=0$.
 
Writing $d_{ij}(s)=|q_i(s)-q_j(s)|$, the Hamiltonian becomes
\[
 H_\delta=\frac{p_r^2}{2}+\frac{x^4}{8}\|\pi\|^2
 -\frac{x^2}{2}\sum_{i<j} \frac{m_im_j}{\sqrt{d_{ij}(s)^2+\delta^2x^4/4}}.
\]
Since the denominators do not vanish on $S_*$, the function $H_\delta$ is smooth up to and across $x=0$.
 
We glue the positive side of this collar to the large-radius region of the original phase space, retaining the whole finite region, and denote the resulting manifold by $\widetilde M$.

It is Hausdorff, since $x\mapsto 2/x^2$ is a diffeomorphism from $(0,\varepsilon)$ onto $(2/\varepsilon^2,\infty)$. Its critical hypersurface is
\[
 Z=\{x=0\}\times\mathbb R_{p_r}\times T^*S_*.
\]
In other words, we attach a hypersurface at infinity, together with the auxiliary collar $x<0$ beyond it, along collision-free normalised shapes; not every possible limit of clusters is included. The origin remains a point of the finite region, away from $Z$.
 
The contact-geometric counterpart of this construction is developed by Miranda--Oms in \emph{The singular Weinstein conjecture}~\cite{miranda2021singular}, where positive-energy hypersurfaces of the restricted planar circular three-body problem are described by $b^3$-contact forms; this provides one dynamical motivation for studying the geometry at infinity. Our aim here is more modest: we use the theorems of Section~3 to describe the reduced space. Applying Reeb-dynamical results to the full softened problem would require verifying the relevant contact-type and global hypotheses on a chosen energy hypersurface.
 
\smallskip\noindent\textbf{Applying our theorem.}
The circle $SO(2)$ fixes $x$ and $p_r$, acts freely on $S_*$, and has the same smooth moment map $J=\pi(is)$ on the collar. The only Laurent coefficient of $\omega$ is $\alpha_3=-4\,dp_r$, so in the notation of Definition~\ref{def:weights}
\[
 a_3(X_J)=\alpha_3(X_J)=0,\qquad a_1=a_2=0,
\]
and all modular weights vanish. The action is free on $Z\cap J^{-1}(0)$, although not on the whole zero level, which contains the origin.
 
The zero level is connected. In the finite region $J(tz,tp)=t^2J(z,p)$, so radial contraction joins every point of $J^{-1}(0)$ to the origin. In the collar, the equation $\pi(is)=0$ cuts out a vector subbundle of $T^*S_*$ over the connected base $S_*$, and its intersection with the finite part of the zero level is connected. Hence all hypotheses of Theorem~\ref{redweight0} are satisfied, and the theorem describes the whole zero-level quotient, including the nonfree orbit at the origin.
 
\smallskip\noindent\textbf{The reduced space and its meaning.}
Let $\mathbb S_*=S_*/SO(2)=\mathbb S\setminus\{c_{12},c_{13},c_{23}\}$ be the shape sphere with its three binary-collision points removed. At zero angular momentum the condition $\pi(is)=0$ says that $\pi$ annihilates the rotation direction, so $\pi$ descends to a covector on $\mathbb S_*$, and cotangent reduction gives $(T^*S_*)\mathbin{\sslash}_0SO(2)=T^*\mathbb S_*$. Denoting by $U_Z$ the image of the added collar in the reduced space, we obtain
\[
 U_Z\cong(-\varepsilon,\varepsilon)_x\times\mathbb R_{p_r}\times T^*\mathbb S_*,
 \qquad
 \omega_{\rm red}=-4\frac{dx}{x^3}\wedge dp_r+\omega_{T^*\mathbb S_*}.
\]
Globally, the quotient has exactly two connected orbit-type strata: a six-dimensional top stratum and the point $o=[z=p=0]$. The five-dimensional critical hypersurface lies inside the top stratum, away from $o$, while $o$ lies in the closure of the top stratum and is an equilibrium of the softened dynamics. With respect to a compatible linear complex structure, the rotation action on phase space has two positive and two negative weights at the origin, so a neighbourhood of $o$ in the quotient is isomorphic to a neighbourhood of the vertex of the conifold $K$ of Example~\ref{ex:conifold}.
 
As predicted by Theorem~\ref{redweight0}, the reduced space carries ordinary singular symplectic geometry in the finite region and $b^3$-geometry at infinity; neither the free theorem nor ordinary singular reduction alone describes it. The two singular features also have different origins. The $b^3$ pole comes from the change of radial coordinate at infinity, where the action is free, while the conifold vertex comes from the fixed point at the origin, in the finite region, where the symplectic form is nonsingular.
 
For $N\ge3$ bodies the same construction works in $\mathbb C^{N-1}$: the top stratum has dimension $4N-6$, the lower stratum is still a single point, and the local model is the quotient by a circle acting with $N-1$ positive and $N-1$ negative weights.
\end{example}
 
\begin{remark}
    For the exact Newtonian interaction, collisions must be excluded so the origin is then absent and the rotation action is free. A McGehee end can still be attached in the same way, but the result only illustrates the free case of Theorem~\ref{redweight0}, which is already covered by Theorem~\ref{thm:bmMWZero}. It is the softening that makes room for a nonfree orbit.
 
    Note also that we reduce by $SO(2)$, and not by the group $O(2)$ used for the particle quotient in~\cite[Section~5]{LMSExamples}. Reflections fix collinear configurations, but they do not belong to our group, so the corresponding stabilisers do not arise here.
\end{remark}
 
\begin{remark}[Infinity and total collision are different transformations]
The blow-up of total collision in the Newtonian problem goes back to McGehee~\cite{McGeheeTriple1974}; its effect on the symplectic form is discussed in~\cite[Section~4]{DKMMcGehee}. Unlike the change of variables at infinity, the total-collision scaling also rescales the momenta, via $p_r=r^{-1/2}v$ and $\pi=r^{1/2}w$. Writing $r=\rho^2$ and denoting by $\lambda_w$ the canonical one-form in $(s,w)$, a direct computation gives
\[
 \lambda=2v\,d\rho+\rho\lambda_w,\qquad
 \omega=d\rho\wedge(2\,dv-\lambda_w)+\rho\omega_w,
 \quad\omega_w=-d\lambda_w.
\]
At $\rho=0$ this form is smooth of rank two, hence degenerate, and all its pairings between shape directions vanish. It is therefore not $b^m$-symplectic, so neither of our main theorems applies directly to the collision blow-up; see~\cite{DKMMcGehee} for the various singular forms produced by changes of variables in celestial mechanics.
\end{remark}
 
\subsection{One projective quotient illustrating both main theorems}
 
\begin{example}[Six classical spins and the Segre cubic]\label{ex:segre}\label{ex:polygons}
A single classical moduli space illustrates both main theorems. Take $N=(S^2)^6$ with the product of the standard coadjoint-orbit forms. The group $G=SO(3)$ acts diagonally and its moment map is
\[
 \nu(v_1,\ldots,v_6)=v_1+\cdots+v_6.
\]
The quotient $R=\nu^{-1}(0)/SO(3)$ is the space of configurations of six spins with zero total angular momentum or, equivalently, the space of closed equilateral hexagons in $\mathbb R^3$ up to translations and rotations~\cite{KapovichMillson}.
 
\smallskip\noindent\textbf{Determining the strata.}
A noncollinear configuration has trivial stabiliser, since a rotation fixing two linearly independent vectors is the identity. A collinear configuration in the zero level has three spins pointing along some unit vector $n$ and three along $-n$, and its stabiliser is the circle $SO(2)$ of rotations about $n$. A rotation through $\pi$ about an axis orthogonal to $n$ reverses all six spins, so such a configuration is determined up to rotation by the unordered partition of the six spins into two triples. Hence there are
\[
 \frac12\binom63=10
\]
collinear classes $s_1,\ldots,s_{10}$, and the orbit-type decomposition of $R$ is
\[
 R=R^\circ\sqcup\{s_1\}\sqcup\cdots\sqcup\{s_{10}\},
 \qquad\dim R^\circ=12-2\dim SO(3)=6.
\]
We denote by $\sigma_R$ the symplectic form on $R^\circ$; each point stratum carries the zero form. So far, this is an instance of Sjamaar--Lerman reduction.
 
From the algebro-geometric point of view, $R$ is the GIT quotient $(\mathbb P^1)^6\mathbin{\sslash} SL(2,\mathbb C)$ with equal weights, which is classically identified with the Segre cubic (see, for example,~\cite[Section~2.1]{HMSVSegre})
\[
 \left\{[t_1:\cdots:t_6]\in\mathbb P^5:
       \sum_i t_i=0,\quad\sum_i t_i^3=0\right\}.
\]
Its ten nodes correspond to the ten collinear classes. At each such class the symplectic slice carries a circle action with two positive and two negative complex weights, so the local model of the quotient is the conifold of Example~\ref{ex:conifold}.
 
\smallskip\noindent\textbf{Nonzero weight: reduce by $S^1\times SO(3)$.} Let $B=(-1,1)_f\times S^1_\theta$ with $Z_B=\{0\}\times S^1$, and consider the $b$-symplectic manifold
\[
 M=B\times N,\qquad
 \omega=\frac{df}{f}\wedge d\theta+\sigma_N.
\]
Let the circle factor act by translation in $\theta$, and let $SO(3)$ rotate the spins as before. The modular covector is $(1,0)$, and the smooth leafwise moment map is $\nu$. The critical hypersurface $Z_B\times N$ is compact and connected, its leaves $\{\theta\}\times N$ are compact, and the full leaf stabiliser is $G_{\mathcal L}=\{1\}\times SO(3)$. Theorem~\ref{thm:transverse} therefore gives
\[
 M \mathbin{\sslash}_{\mathbf0}(S^1\times SO(3))
 =(Z_B\times\nu^{-1}(0))/(S^1\times SO(3))\cong R.
\]
The pole disappears: the reduced space is stratified symplectic rather than $b$-symplectic, with the same six-dimensional stratum and ten point strata as $R$. The action on the level set is not free, since collinear configurations have stabiliser $\{1\}\times SO(2)$.
 
\smallskip\noindent\textbf{Zero weights: reduce by $SO(3)$ alone.}
Now let $C\subset N$ denote the collinear locus, consider
\[
 M_0=(B\times N)\setminus(Z_B\times C),
\]
and let only $G=SO(3)$ act, trivially on $B$. Its moment map is $\nu$, all its modular weights vanish, and the deletion makes the action free on the critical part of the zero level. The zero level is connected, and Theorem~\ref{redweight0} gives
\[
 Q_0=(B\times R)\setminus
       (Z_B\times\{s_1,\ldots,s_{10}\}).
\]
The top stratum $B\times R^\circ$ is eight-dimensional, with form $df/f\wedge d\theta+\sigma_R$ and critical hypersurface $Z_B\times R^\circ$. There are twenty lower strata,
\[
 (-1,0)\times S^1\times\{s_j\},\qquad
 (0,1)\times S^1\times\{s_j\},\qquad 1\le j\le10,
\]
each of which is a symplectic surface with form $df/f\wedge d\theta$ and stabiliser type $SO(2)$.
\end{example}
 
\subsection{Goldman twists: changing the group changes the conclusion}
 
\begin{example}[A singular Goldman twist quotient]
\label{ex:toledo}\label{ex:toledo-stratified}
Our last example shows that, on one and the same manifold, changing the choice of which group acts changes which theorem applies. Fix $-2<k<2$. The relative $SU(2)$ character variety of the one-holed torus is
\[
 X=\{(A,B)\in SU(2)^2:\operatorname{tr}[A,B]=k\}/SU(2),
\]
where $SU(2)$ acts by simultaneous conjugation. It is a smooth symplectic sphere $(X,\sigma_k)$. In the Fricke trace coordinates $x=\operatorname{tr}A$, $y=\operatorname{tr}B$, $z=\operatorname{tr}AB$, it is the compact component of the real cubic surface $x^2+y^2+z^2-xyz=k+2$ (see ~\cite{GoldmanToledo,GoldmanTorus}). Note that $x,y,z\in[-2,2]$, since they are traces of elements of $SU(2)$. Setting $r=\sqrt{k+2}<2$ and completing the square, we obtain
\[
    (z-xy/2)^2 +(1-x^2/4)y^2 = r^2-x^2.
\]
Hence the fibres of the projection to $x$ are ellipses for $|x|<r$, the single points $(\pm r,0,0)$ for $x=\pm r$, and empty for $|x|>r$. In particular, the fibre over $x=0$ is the circle $C=\{y^2+z^2=k+2\}$.
 
\smallskip
We now consider circle actions on $X$ given by twist flows. We normalise the Goldman twist flow of $x=\operatorname{tr}A$ to an effective $2\pi$-periodic circle action~\cite{GoldmanXia}. For a suitable orientation of its generator $X_h$, its Hamiltonian is
\[
 h=c\bigl(\arccos(x/2)-\pi/2\bigr),\qquad c>0,
 \qquad\iota_{X_h}\sigma=dh.
\]
The function $h$ takes values in $[-a,a]$ for some $a>0$, and it is smooth even at its extrema because $|x|\le r<2$. The action has two fixed points $p_\pm$, at which $h=\pm a$, and acts freely on the circle $C=h^{-1}(0)$. Near $C$ we have $\sigma=d\theta\wedge dh$, so $\sigma/h$ is a $b$-symplectic form on $X$ with critical set $C$.
 
\smallskip\noindent\textbf{An ordinary singular quotient of two factors.}
On the product of two copies of $X$, indexed by $i=2,3$, let $K=\Delta S^1$ act by the diagonal twist. Its moment map is $h_2+h_3$, and we set
\[
 L=\{h_2+h_3=0\},\qquad Q=L/K.
\]
The only nonfree points of $L$ are $f_+=(p_+,p_-)$ and $f_-=(p_-,p_+)$, both of which are fixed by $K$. Therefore
\[
 Q=Q^\circ\sqcup\{q_+\}\sqcup\{q_-\},\qquad
 Q^\circ\cong(-a,a)_t\times S^1_\phi,
\]
where $q_\pm=[f_\pm]$, $t=h_2=-h_3$ and $\phi=\theta_2-\theta_3$, and the reduced form is $\sigma_Q=d\phi\wedge dt$. As a topological space $Q$ is a sphere, but its reduced smooth structure has two cone points, each modelled on $\mathbb C^2\mathbin{\sslash}_0S^1$ with weights $(1,-1)$. Thus a topological sphere obtained by reduction need not be a single smooth symplectic stratum.
 
\smallskip\noindent\textbf{Introducing a pole on a third factor.}
On
\[
 M=X \times X \times X,\qquad
 \Omega=\frac{\sigma_1}{h_1}+\sigma_2+\sigma_3,\qquad
 Z=C\times X\times X,
\]
let $A=S^1$ act by the twist on the first factor, and let $K$ act diagonally on the last two factors as before. Their moment components are $\log|h_1|$ and $\mu=h_2+h_3$, respectively, and the modular covector of $T=A\times K$ is $(-1,0)$. We compare three choices of group and manifold.
 
\smallskip\noindent\textbf{Case 1: $G=K$ on all of $M$.}
The ordinary quotient at $\mu=0$ is $X\times Q$. Its top stratum carries the form $\sigma_1/h_1+\sigma_Q$, but the two lower strata $X\times\{q_\pm\}$ also carry poles, with form $\sigma_1/h_1$. The action is not free on $C\times\{f_+,f_-\}$, so Theorem~\ref{redweight0} does not apply even though all weights of $K$ vanish; indeed, the quotient is not a stratified $b$-symplectic space in our sense, since its lower strata are not symplectic.
 
\smallskip\noindent\textbf{Case 2: $G=K$ after removing the obstruction.}
Let
\[
 M^\circ=M\setminus(C\times\{f_+,f_-\}).
\]
The action is now free on the critical part of the zero level, while the moment map and the vanishing of the weights are unchanged. Theorem~\ref{redweight0} applies and gives
\[
 Q_b=(X\times Q)\setminus(C\times\{q_+,q_-\}).
\]
The top stratum is four-dimensional, with form $\sigma_1/h_1+\sigma_Q$ and critical hypersurface $C\times Q^\circ$. Writing $U_\pm=\{\pm h_1>0\}$, the four lower strata are $U_\pm\times\{q_+\}$ and $U_\pm\times\{q_-\}$. Each is an ordinary symplectic surface with form $\sigma_1/h_1$ and stabiliser type $K$.
 
\smallskip\noindent\textbf{Case 3: $G=T=A\times K$ on all of $M$.}
We return to the full product and let the whole torus act. The critical hypersurface is compact and connected, its leaves $\{c\}\times X\times X$ are compact, and the highest weight is nonzero. Since $A$ acts freely on $C$, the full stabiliser of a leaf is $\{1\}\times K$, and Theorem~\ref{thm:transverse} gives
\[
 M\mathbin{\sslash}_{\mathbf0}T
 =(C\times L)/(A\times K)\cong Q.
\]
Once again the pole disappears, while the two-dimensional symplectic stratum and the two point strata survive. The exceptional stabiliser $\{1\}\times K$ in $T$ is permitted by Theorem~\ref{thm:transverse}, which requires no freeness.
\end{example}

\section*{AI disclosure and acknowledgements}
The initial research and first draft
 were completed  without AI assistance. During revision we used ChatGPT (GPT-6.2 Astra Extra High) in working on the examples in Section 4. In particular 
 it helped us develop the Segre cubic example 
 (Example~\ref{ex:polygons}) and refine our treatment of the 
 Goldman twist quotient (Example~\ref{ex:toledo}).
 We also used it 
 to help develop the argument for Proposition~\ref{prop:global-weights} on modular weights, and to revise the prose. We used Claude Opus 5.5 for a final stylistic revision.
 
The third author is deeply grateful to the Institute for Advanced Study for its hospitality during her stay as part of the Special Year on Symplectic Geometry and Conformally Symplectic Dynamics, during which the article was substantially completed.

\bibliographystyle{amsplain}
\bibliography{references}
\end{document}